\documentclass[11pt]{article}
\usepackage[a4paper,margin=29mm]{geometry}
\usepackage[T1]{fontenc}
\usepackage{lmodern,microtype,needspace}
\usepackage{amsmath,amssymb,amsthm,mathtools,bm}
\usepackage{enumitem,booktabs,array}
\usepackage[hidelinks]{hyperref}
\hypersetup{pdfauthor={Jiaping Yang},pdftitle={Sparsity and Microscopic Uniqueness in Divergence-Regularized Quadratic Optimal Transport},pdfkeywords={optimal transport, convex divergence, sparsity, regular variation, microscopic limits}}
\allowdisplaybreaks[2]
\setlist[enumerate]{leftmargin=*,itemsep=3pt}
\numberwithin{equation}{section}
\newtheorem{theorem}{Theorem}[section]
\newtheorem{lemma}[theorem]{Lemma}
\newtheorem{proposition}[theorem]{Proposition}
\newtheorem{corollary}[theorem]{Corollary}
\theoremstyle{definition}
\newtheorem{assumption}{Assumption}
\newcommand{\R}{\mathbb R}
\newcommand{\dd}{\mathrm d}
\newcommand{\eps}{\varepsilon}
\newcommand{\one}{\mathbf 1}
\newcommand{\Leb}{\mathcal L^d}
\newcommand{\OT}{\operatorname{OT}}
\newcommand{\RV}{\operatorname{RV}}
\newcommand{\supp}{\operatorname{supp}}
\newcommand{\id}{\operatorname{Id}}
\newcommand{\abs}[1]{\lvert #1\rvert}
\newcommand{\Q}{Q_0}
\newcommand{\V}{\mathcal V}

\title{Sparsity and Microscopic Uniqueness in\\ Divergence-Regularized Quadratic Optimal Transport}
\author{Jiaping Yang\thanks{School of Mathematical Sciences, Fudan University, Shanghai 200433, China\protect\newline (\href{mailto:jpyang22@m.fudan.edu.cn}{\texttt{jpyang22@m.fudan.edu.cn}}).}}
\date{}
\newenvironment{keywords}{\par\noindent\textbf{Keywords:} }{\par}
\newenvironment{MSCcodes}{\par\noindent\textbf{MSC 2020:} }{\par}
\begin{document}
\maketitle
\begin{abstract}
In regularized quadratic optimal transport, full support is compatible with arbitrarily small objective gaps. For compactly supported marginals with bounded densities in Euclidean space, we measure volumes and plan densities relative to their product. Our analysis complements local support estimates through a midpoint argument and convex duality. The density penalty is lower semicontinuous, strictly convex and superlinear. Its continuous derivative on the positive half-line has a finite right limit at zero. Subtracting this limit defines the shifted derivative, which determines a length scale together with the dimension and penalty weight. As the weight vanishes, the minimizer's support volume is comparable to this length raised to the ambient dimension. Consider any feasible family whose objective gap above the regularized minimum is of smaller order than the squared length. Its effective volume, the least volume carrying a fixed mass fraction strictly between zero and one, is comparable to the minimizer's support volume precisely when some fixed dilation at least doubles the shifted derivative at all large arguments. If the supports are convex and densities bounded away from zero, we divide displacements from the Brenier map by this length. The joint law of the source and the rescaled displacement converges weakly exactly when the shifted derivative varies regularly or rapidly at infinity. Neither criterion implies the other.
\end{abstract}


\section{Introduction}
\label{sec:intro}
Optimal transport asks how to move mass between two prescribed distributions at minimum cost. On finite sets, a plan is a nonnegative matrix with prescribed row and column sums. For identical uniform marginals, the diagonal plan has zero quadratic cost. Redistributing the same small fraction of each point's mass uniformly over the set makes every entry positive at arbitrarily small cost.

In the continuum, a plan is a joint law of a source point $x$ and a destination $y$. What replaces the count of nonzero entries? We measure volume by the product of the marginals. The volume of a set is the probability that a source and a destination drawn independently form a pair in that set. For uniform marginals on finite sets, the support volume is exactly the fraction of nonzero entries in the transport matrix. For unequal masses, each pair contributes the product of its marginal masses.

A set of zero volume can carry all the transported mass. For instance, take both marginals to be uniform on $[0,1]$. The plan $y=x$ minimizes the mean squared distance and assigns unit mass to the diagonal. The diagonal has zero volume because two independent uniform draws almost surely miss it.

More generally, for compactly supported, absolutely continuous marginals, the unregularized quadratic optimal plan sends almost every $x$ to a single destination $T(x)$, where $T$ is the gradient of a convex function \cite{Brenier,Santambrogio}. The graph of $T$ replaces the diagonal and again has zero volume.

One way to regularize transport is to require a density relative to the product measure and penalize it with a superlinear convex function \cite{DMG,TGS}. In the interval example, confining the mass to a narrow strip around the diagonal keeps the transport cost small. As the strip narrows, however, the average density rises. Jensen's inequality and superlinearity then force the unweighted penalty integral to diverge.

How fast does the minimizer's support volume shrink as the penalty weight tends to zero? A plan with a small objective gap can have full support yet assign little mass to most of the domain. We ask when the minimizer's support volume predicts the least volume carrying a fixed fraction of the mass of a near-optimal plan.

The volume alone tells us little about the distribution of mass within the strip. Most of the mass may lie much closer to the diagonal than the strip width suggests. For general marginals the spread around $T(x)$ may depend on the source point $x$. To retain this dependence, we study the joint law of $x$ and the displacement $y-T(x)$ after rescaling. When does this law converge weakly as the penalty weight vanishes?

Let $\mu,\nu$ be probability measures on $\R^d$ ($d\geq1$) with compact supports $X,Y$ and densities $\rho_0,\rho_1$ when these exist. Write $\lambda$ for their product and $\Pi(\mu,\nu)$ for their couplings \cite{PC,Santambrogio}. For the cost $c(x,y)=|x-y|^2/2$ and weight $\eps>0$, consider
\begin{equation}\label{eq:problem}
 \V_{f,\eps}:=\inf_{\pi\in\Pi(\mu,\nu)}\left\{\int c\dd\pi+\eps\int f\left(\frac{\dd\pi}{\dd\lambda}\right)\dd\lambda\right\}.
\end{equation}
The objective $\mathcal F_{f,\eps}$ is infinite for plans without a density relative to $\lambda$. Write $\OT$ for the unregularized minimum. The penalty $f$ is lower semicontinuous, strictly convex and superlinear. Its derivative $F$ is continuous on $(0,\infty)$ and extends to zero with finite value $a=f'(0+)$. A finite slope at zero allows the minimizing density to vanish.

For a plan $\pi_\eps$ of finite energy with density $r_\eps$, let $\mathsf V_\eps(t)$ denote the volume of the set where the density exceeds $t$. Its \emph{effective volume} $v_\eta(\eps)$ is the infimum of the volumes of measurable sets carrying at least $1-\eta$ of its mass, with $0<\eta<1$ fixed.

Unit mass spread over a volume $1/N$ has average density $N$. The shifted derivative $P=F-a$ links the displacement scale $\ell_\eps$ to the density scale $N=N_\eps=\ell_\eps^{-d}$ through the balance $\ell_\eps^2=\eps P(N)$. A feasible family is \emph{near-optimal} if its objective gap above the regularized minimum is $o(\ell_\eps^2)$.

Write $\pi_\eps^*=r_\eps^*\lambda$ for the unique minimizer (Lemma~\ref{lem:dual}(i)), omitting stars when clear. Mixing in the product coupling with positive weight gives full support. The weight bounds the change in total variation. By convexity and Jensen's inequality the gap is at most this weight times $\int c\dd\lambda$, so a weight of $o(\ell_\eps^2)$ ensures near-optimality.

\subsection{Main results}
For bounded marginal densities, the minimizer's support volume is comparable to $N^{-1}$ as $\eps\downarrow0$ (Lemma~\ref{lem:dual}(ii) and \eqref{eq:universal_support}). Theorem~\ref{thm:effective_volume} gives sets $E_\eps$ of volume $O(N^{-1})$ whose mass tends to one for every near-optimal family.

When is this scale sharp? For any near-optimal family, the effective volume is comparable to $N^{-1}$ for some fixed mass fraction if and only if $P$ has a positive lower Matuszewska index. The comparison then holds for every fixed fraction. Equivalently, some fixed dilation at least doubles $P$ at all large arguments. If this fails, the effective volume is $o(N^{-1})$ along a single sequence of weights tending to zero. The sequence depends only on $P$ and $d$ and is common to all such families and fractions. Neither convex supports nor a positive lower density bound are needed.

Suppose in addition that the supports are convex with nonempty interiors and the densities are bounded away from zero there. Fix a near-optimal family and draw $(x,y)$ from its plan at weight $\eps$. Let $\Gamma_\eps$ denote the joint law of the source and the rescaled displacement $(y-T(x))/\ell_\eps$. By Theorem~\ref{thm:uniqueness}, this law converges weakly as the weight vanishes if and only if $P$ varies regularly or rapidly at infinity. For $\mu$-almost every source point, the limiting conditional law is a point mass at zero under slow variation. It has a Barenblatt density under regular variation of positive index and is uniform on an ellipsoid under rapid variation.

Exact minimizers with uniform marginals on $[0,1]$ separate the criteria. For $P(t)=\log(1+t)$, the rescaled displacement converges in law to zero while the effective volume is $o(N^{-1})$ for every fixed mass fraction. Now set $P(t)=t\exp(\tfrac12\sin(\log t))$ for $t\geq1$ and $P(t)=t$ below one. The effective volume remains comparable to $N^{-1}$, yet the rescaled displacement has at least two distinct subsequential limits in law.

The oscillatory example also illustrates stability at a common scale. For any two near-optimal families at the same weight $\eps$, the total variation distance between their joint laws of the source and the rescaled displacement tends to zero as $\eps\downarrow0$. For fixed marginals and penalty under the stronger geometric assumptions, this convergence for every pair of near-optimal families is equivalent to the two-sided effective volume estimate (Corollary~\ref{cor:sharp_tv}(ii)). Both hold precisely when no subsequential weak limit of $\Gamma_\eps$ charges zero displacement (Theorem~\ref{thm:nondegenerate}).

\subsection{Relation to previous work}
Sparsity has been studied in discrete transport \cite{BSR} and in continuous quadratic transport \cite{LMM}. For the quadratic penalty relative to the product measure, previous work covers dual potentials \cite{Nutz}, concentration and bias \cite{WX}, sparsity in one dimension \cite{GNscalar} and a sharp tube bound for affine Brenier maps with a symmetric positive definite linear part \cite{NCNN}. The latter result assumes that the source density is bounded above and away from zero on a bounded connected Lipschitz domain and vanishes elsewhere. Under smoothness and domain regularity assumptions, Gonz\'alez-Sanz and Nutz obtain sharp support and potential estimates \cite{GNI}. After centering at $T(x)$ and rescaling, the sections converge to ellipsoids in Hausdorff distance, while the conditional laws converge to explicit profiles in total variation. Both limits are uniform for $x$ in compact subsets of the source interior \cite[Theorem~1.2]{GNII}.

Gvalani and Koch \cite[Theorem~6 and Proposition~9]{GK} obtain local support bounds at scales above a critical radius, assuming a uniform positive lower bound on the average source density over the relevant balls. Their four-point argument applies to strictly convex, superlinear penalties twice differentiable on $(0,\infty)$ with finite right derivative at zero. Writing $\delta$ for their parameter, we halve their objective to obtain cost $|x-y|^2/2$ and weight $\eps=\delta^2/2$. After subtraction of the tangent at zero, monotonicity of $P$ makes the critical radius comparable to $\ell_\eps$, with constants depending on the geometry and the Lipschitz bound of the comparison field \cite[Section~3, proof of Theorem~6, Step~4]{GK}.

For power penalties with $1<p\leq2$, Gonz\'alez-Sanz, Gvalani, and Koch prove sharp interior bounds on section radii under regularity assumptions \cite{GGK}. In this range, Cheng, Koch, and Xiao obtain two-sided bounds on conditional supports up to the boundary for $C^{0,\alpha}$ densities bounded above and away from zero on $C^{1,\alpha}$ domains with a bi-$C^{1,\alpha}$ transport map \cite[Theorem~1.2]{CKX}.

In Section~\ref{sec:main}, averaging the $\nu$-measures of superlevel sections against $\mu$ lets us compare support and effective volumes without assuming smoothness of $T$.

Sharp rates for the entropic optimal value follow from Minty's trick combined with block approximation \cite{CPT} or from quantization \cite{EN}. Garriz-Molina, Gonz\'alez-Sanz, and Mordant identify the leading constant for quadratic penalties through Barenblatt profiles \cite[Theorem~1.1]{GGM}. Cardoso-Perell\'o, Gonz\'alez-Sanz, and Nutz combine local minimization and marginal recovery to obtain sharp asymptotics for power penalties and entropy, allowing certain unbounded supports \cite{CGN}. Their analysis assumes a globally $C^2$ Brenier potential with Hessian bounded above and below by positive multiples of the identity \cite[Assumption~(A2)]{CGN}. For our microscopic limits, we use integrability of the Hessian and convergence in $L^1$ of the rescaled transport gap to a quadratic form on bounded sets of source displacements (Appendix~\ref{app:classical_geometry}).

\subsection{Outline of the proofs}
In Section~\ref{sec:main} a midpoint comparison in Minty coordinates bounds the volume of $E_\eps$, a superlevel set of the dual slack. Duality bounds the mass outside $E_\eps$ by the objective gap divided by $\ell_\eps^2$. Under the growth condition on $P$, a density tail estimate for minimizers extends to near-optimal plans and supplies the matching lower bound on effective volume.

Under the stronger geometric assumptions, fix a near-optimal family and a subsequence along which the normalized slopes $A_N(p)=P(Np)/P(N)$ converge in $[0,\infty]$ at each continuity point $p>0$ of a nondecreasing, right-continuous limit $A$. The primitive of this limit and the quadratic expansion of the transport gap define a local energy at $\mu$-almost every source point. After minimizing at each source point, we recover the target marginal by redistributing mass on two scales (Appendix~\ref{app:recovery}). A Fenchel--Young residual controls both the stable convergence of the joint laws with respect to the source and the $L^1(\mu)$ convergence of the normalized conditional energies to the local minima (Theorem~\ref{thm:microscopic_limits}).

On this subsequence the joint densities converge in $L^1$ on annuli about zero. For two near-optimal families the mass at zero displacement in their common limit bounds the limsup of the total variation distance between their joint laws. When this mass is positive, we attain the bound for any prescribed first family by recovering both marginals under a fixed cap on the rescaled density and then raising the cap diagonally (Corollary~\ref{cor:sharp_tv}(i)).

Distinct slope limits can induce the same law. For the converse in Theorem~\ref{thm:uniqueness}, assume the full family $\Gamma_\eps$ converges weakly. If the limit is concentrated at zero displacement, then $P$ varies slowly. Otherwise the conditional densities away from zero determine the shifted response on the open interval in \eqref{eq:onset_identification}. Comparing $A_N$ and $A_{cN}$ for each fixed $c>0$ then forces regular variation of positive index or rapid variation.

\section{Volume estimates for exact and near-optimal plans}
\label{sec:main}
\subsection{Superlevel sets and support volume}
We use the Euclidean norm on vectors and the operator norm on matrices. Write $B_r(x)$ for the open ball and $\delta_0$ for the Dirac probability at zero. Set $B_r=B_r(0)$ and denote Lebesgue volumes by $\omega_d=\Leb(B_1)$ and $|E|=\Leb(E)$. We take penalty conjugates over $[0,\infty)$, extend densities by zero and use the continuous density from Lemma~\ref{lem:dual}(i) for minimizers.

Unless specified otherwise, limits are taken as $\eps\downarrow0$, and $C,c>0$ denote constants independent of $\eps$. We write $a_\eps\asymp b_\eps$ for positive quantities whose ratio stays bounded above and away from zero for small $\eps$. Subscripts indicate parameter dependence.

Set $Z_0=(X+Y)/2$. For a nonnegative measurable $r$ on $X\times Y$, write $\mathsf V(t)=\lambda\{r>t\}$ and $m(t)=\int_{\{r>t\}}r\dd\lambda$.

\begin{proposition}\label{prop:geom}
Let $\mu,\nu$ have bounded densities and compact supports $X,Y\subset\R^d$. Let $f$ be proper, lower semicontinuous and convex, finite on $(0,\infty)$. Fix $\eps>0$ and a nonnegative measurable $r$. Suppose the marginals of $r\lambda$ are dominated by $\mu,\nu$, respectively, and
\[
 \frac{x\cdot y-U(x)-V(y)}{\eps}\in\partial f(r(x,y))\quad\lambda\text{-a.e.}
\]
for finite measurable functions $U,V$.

\textup{(i)} For $0\leq t<u$ with finite $a_t=f'_+(t)$ and $a_u=f'_+(u)$, set $D_\eps(t,u)=\eps(a_u-a_t)$. For every measurable $Z\subset\R^d$ the localized volume satisfies
\begin{equation}\label{eq:mintybnd}
 \lambda\left\{r>t,\ \frac{x+y}{2}\in Z\right\}
 \leq C\Leb(Z\cap Z_0)\left(u^{-1}+D_\eps(t,u)^{d/2}\right).
\end{equation}
The full superlevel volume satisfies
\begin{equation}\label{eq:general_lower}
 \mathsf V(t)\geq \max\left\{\frac{m(t)-m(u)}{u},\ c\,m(u)^2\min\{1,D_\eps(t,u)^{d/2}\}\right\}.
\end{equation}

\textup{(ii)} Suppose also that $F=f'$ is continuous and strictly increasing on $(0,\infty)$, with $F(0)=F(0+)$. For each $t\geq0$ with $F(t)$ finite, the equation
\begin{equation}\label{eq:threshold_balance}
 \eps [F(n_\eps(t))-F(t)]\,n_\eps(t)^{2/d}=1
\end{equation}
has a unique solution $n_\eps(t)>t$, and
\begin{equation}\label{eq:universal_volume}
 c\,m(t)^2\min\{1,n_\eps(t)^{-1}\}\leq \mathsf V(t)
 \leq C\min\{1,n_\eps(t)^{-1}\}.
\end{equation}
In (i) the constant $C$ depends only on $d$ and the density bounds, and $c$ only on $d$ and a bounded set containing $Z_0$. In (ii) both constants depend only on these data.
\end{proposition}

\begin{proof}
Let $C_0=\max_i\|\rho_i\|_\infty$ and $q(x,y)=x\cdot y-U(x)-V(y)$. The subgradient relation implies $r>t\Rightarrow q\geq\eps a_t$ and $q>\eps a_u\Rightarrow r>u$. In Minty coordinates $z=(x+y)/2$ and $w=(x-y)/2$ \cite{CPT}, the cross difference is
\[
 q(x,y')+q(x',y)-q(x,y)-q(x',y')=\abs{w-w'}^2-\abs{z-z'}^2.
\]
Suppose $z=z'$ and both densities exceed $t$. If $\abs{w-w'}>R:=\sqrt{2D_\eps(t,u)}$, the crossed sum exceeds $2\eps a_u$, so at least one crossed density exceeds $u$.

Write $W=\{w:r(z+w,z-w)>t\}$ and $g_z(w)=\rho_0(z+w)\rho_1(z-w)$. Where the product density is positive, the subgradient relation holds Lebesgue-a.e. The four linear maps from $(z,w,w')$ to the original and crossed pairs are surjective, so the preimages of the exceptional set are null. For a.e. $z$ with $\int_Wg_z>0$, Fubini's theorem allows us to choose $w\in W$ of positive weight with the row and column bounds at $z+w,z-w$ and all four relations valid for a.e. $w'\in W$ of positive weight. Then
\begin{align*}
 u\int_{W\setminus B_R(w)} g_z(w')\dd w'
 &\leq\int_W [r(z+w,z-w')+r(z+w',z-w)]g_z(w')\dd w'\\
 &\leq C_0\left(\int r(z+w,y')\nu(\dd y')+\int r(x',z-w)\mu(\dd x')\right)\leq2C_0.
\end{align*}
The ball $B_R(w)$ contributes at most $C_0^2\omega_d R^d$. Integration in $z$ with Jacobian $2^d$ proves \eqref{eq:mintybnd}.

The first lower bound follows from $m(t)-m(u)\leq u\mathsf V(t)$. For the second, assume $D=D_\eps(t,u)>0$. Restrict $r\lambda$ to $\{r>u\}$ and partition its Minty projection into at most $C\max(1,D^{-d/2})$ cubes of diameter $\leq\sqrt D$. The subplans $\gamma_i$ have masses $m_i$ summing to $m(u)$.
Within each cube the bound $|z-z'|^2\leq D$ makes the crossed sum at least $2\eps a_u-D>2\eps a_t$, so one crossed density exceeds $t$.
Since $\sum_i\gamma_{i,X}\otimes\gamma_{i,Y}\leq(\sum_i\gamma_{i,X})\otimes(\sum_i\gamma_{i,Y})\leq\lambda$, the crossed subgradient relations hold a.e. Integrating against $\gamma_i\otimes\gamma_i$ and using symmetry, we obtain $(\gamma_{i,X}\otimes\gamma_{i,Y})(\{r>t\})\geq m_i^2/2$. Summation over the $J$ cubes and the Cauchy--Schwarz inequality now imply $\mathsf V(t)\geq m(u)^2/(2J)$, proving \eqref{eq:general_lower}.

The left side of \eqref{eq:threshold_balance} increases continuously and strictly from zero to infinity on $(t,\infty)$. Taking $u=n_\eps(t)$ balances the terms since $D_\eps(t,u)^{d/2}=u^{-1}$. The upper bound follows from \eqref{eq:mintybnd} and $\mathsf V(t)\leq1$. Since $m(t)\leq1$, the lower bound follows from the first term in \eqref{eq:general_lower} if $m(u)<m(t)/2$ and the second otherwise.
\end{proof}

To relate superlevel sets to topological supports, we also allow $a=\lim_{t\downarrow0}f'(t)=-\infty$. This includes penalties with $f(0)=+\infty$.

\begin{lemma}\label{lem:dual}
\textup{(i)} Let $X,Y$ be compact, and let $f:[0,\infty)\to(-\infty,\infty]$ be proper, lower semicontinuous, convex and superlinear, and finite, strictly convex and $C^1$ on $(0,\infty)$. For every $\eps>0$, the problem \eqref{eq:problem} has a unique minimizer $\pi_\eps=r_\eps\lambda$ and Lipschitz potentials $U_\eps,V_\eps$ satisfying
\begin{equation}\label{eq:response}
 r_\eps(x,y)=R_f(q_\eps(x,y)/\eps),\qquad q_\eps=x\cdot y-U_\eps(x)-V_\eps(y),
\end{equation}
where $R_f=(f^*)'$. Both marginal equations hold on the full supports.

The Lipschitz bounds are uniform in $\eps>0$. After gauge normalization the potentials are uniformly bounded for $0<\eps\leq1$. If $X$ is connected, they are unique up to opposite additive constants.

\textup{(ii)} Suppose also that $\mu$ is nonatomic and $\nu$ vanishes on affine hyperplanes. For every $s\in\R$ we have
\begin{equation}\label{eq:slack_null_levels}
 \lambda\{q_\eps=s\}=0.
\end{equation}
For $t\geq0$ with $F(t)$ finite, set $E_t=\{r_\eps>t\}$. With closure in $X\times Y$ we have
\begin{equation}\label{eq:support_identity}
 \supp(\pi_\eps|_{E_t})=\overline{E_t},\qquad
 \lambda(\overline{E_t})=\mathsf V_\eps(t).
\end{equation}
If $a>-\infty$, then $\lambda(\supp\pi_\eps)=\mathsf V_\eps(0)$. If $a=-\infty$, then $\supp\pi_\eps=X\times Y$.
\end{lemma}
\begin{proof}
\textup{(i)} Since the marginals fix the second moments, minimizing the objective amounts to maximizing the bilinear payoff minus the penalty. The corresponding dual problem \cite{DMG,Nutz,TGS}, \cite[Section~2.3 and Appendix~A]{GK} is to minimize
\[
 \int U\dd\mu+\int V\dd\nu+\eps\int f^*((x\cdot y-U-V)/\eps)\dd\lambda.
\]
Weak duality with the product coupling bounds this functional below. It is finite on continuous pairs. The continuous response $R_f$ vanishes exactly on $(-\infty,a]$ (empty if $a=-\infty$) and inverts $F$ where positive. Its limits at $-\infty$ and $+\infty$ are $0$ and $+\infty$.

For fixed $V$, the first marginal equation determines the unique minimizing $U$. Comparing this equation at $x,x'$ shows that $|U(x)-U(x')|\leq\sup_{y\in Y}|(x-x')\cdot y|$. The same argument applies to $V$ for fixed $U$.

For each continuous pair in a minimizing sequence, first minimize over $U$ with $V$ fixed, then over $V$ with the updated $U$ fixed. Normalize by opposite additive constants so that $U$ vanishes at a fixed source point. The second marginal equation places $V(y)+\eps F(1)$ between the extrema of $x\cdot y-U(x)$ on $X$. Together with the Lipschitz estimates, this bounds the normalized pairs for fixed $\eps$ and uniformly for $0<\eps\leq1$.

By Arzel\`a--Ascoli and continuity of $f^*$, a subsequence converges uniformly to a minimizing Lipschitz pair. First variations against continuous tests recover the marginal equations a.e. and continuity extends them to the supports. Fenchel equality proves optimality and strict convexity ensures uniqueness.

For connected $X$, let $(U,V)$ and $(\widetilde U,\widetilde V)$ be optimal Lipschitz pairs. Their densities agree everywhere by uniqueness, continuity and $\supp\lambda=X\times Y$. On $\{r_\eps>0\}$ invertibility gives $(\widetilde U-U)(x)+(\widetilde V-V)(y)=0$. For each $x$ the first marginal supplies a $y$ with $r_\eps(x,y)>0$. Positivity persists near $x$ for this $y$, so $\widetilde U-U$ is locally constant and hence constant on $X$. The second marginal fixes the opposite constant on $Y$.

\textup{(ii)} Fix $s$ and put $E_x=\{y:q_\eps(x,y)=s\}$. For $x\ne x'$, the intersection $E_x\cap E_{x'}$ lies in the $\nu$-null hyperplane $(x-x')\cdot y=U_\eps(x)-U_\eps(x')$. Since $\mu$ is nonatomic, the integral of $\nu(E_x\cap E_{x'})$ against $\mu\otimes\mu$ vanishes. By Fubini's theorem this integral equals $\int\mu\{x:q_\eps(x,y)=s\}^2\dd\nu(y)$, proving the null level assertion.
It follows from \eqref{eq:response} that $E_t=\{q_\eps>\eps F(t)\}$ is relatively open and $\overline{E_t}\setminus E_t\subset\{q_\eps=\eps F(t)\}$ is null. The density is continuous and positive on $E_t$, so the full support of $\lambda$ implies \eqref{eq:support_identity}. If $a=-\infty$, the response is everywhere positive.
\end{proof}

Under the marginal hypotheses of Proposition~\ref{prop:geom}, the minimizer satisfies $m(0)=1$. Lemma~\ref{lem:dual}(ii) identifies its support volume with $\mathsf V_\eps(0)$. For finite $a$, set $N=n_\eps(0)$. As $\eps\downarrow0$, we have $N\to\infty$, and \eqref{eq:universal_volume} reduces to
\begin{equation}\label{eq:universal_support}
 \mathsf V_\eps(0)\asymp N^{-1},\qquad \eps N^{2/d}[F(N)-a]=1.
\end{equation}

\subsection{Effective volume of near-optimal plans}\label{sec:effective_volume}
For a feasible $\pi$ of finite energy, set
\[
 \delta_\eps(\pi)=\frac{\mathcal F_{f,\eps}(\pi)-\V_{f,\eps}}{\ell_\eps^2},
 \qquad A_N(p)=\frac{P(Np)}{P(N)}\quad(p\geq0).
\]
Since $P$ is increasing, positivity of its lower Matuszewska index is equivalent to the lower power bound $P(ct)\geq C^{-1}c^{\beta_-}P(t)$ for some $\beta_->0$ and $C\geq1$, uniformly for all sufficiently large $t$ and all $c\geq1$ \cite{BGT}.

\ifdefined\Needspace\Needspace{8\baselineskip}\fi
\begin{theorem}\label{thm:effective_volume}
Let $\mu,\nu$ have compact supports and bounded densities. Assume the hypotheses on $f$ in Lemma~\ref{lem:dual}(i) with finite $a=f'(0+)$.

\textup{(i)} For each $\eps>0$ there is a Borel set $E_\eps\subset X\times Y$ satisfying
\begin{equation}\label{eq:common_volume}
 \lambda(E_\eps)\leq C N^{-1},\qquad
 \pi(E_\eps^c)\leq\delta_\eps(\pi)
\end{equation}
for every feasible plan $\pi$ of finite objective value. The constant $C$ depends only on $d$, the density bounds and a bounded set containing $Z_0$.

\textup{(ii)} Every near-optimal family satisfies $v_\eta(\eps)=O_\eta(N^{-1})$ for each fixed $\eta\in(0,1)$. The two-sided estimate $v_\eta(\eps)\asymp_\eta N^{-1}$ holds for some \textup{(equivalently, every)} fixed $\eta\in(0,1)$ if and only if $P$ has a positive lower Matuszewska index.

\textup{(iii)} If the lower power bound fails, there is a sequence $\eps_n\downarrow0$ depending only on $P$ and $d$ such that upon setting $N_n=N_{\eps_n}$ we have
\[
 A_{N_n}\to1\quad\text{locally uniformly on }(0,\infty),\qquad
 N_n v_\eta(\eps_n)\to0
\]
for every near-optimal family and every fixed $\eta\in(0,1)$.
\end{theorem}

\begin{proof}
\textup{(i)} Write $\ell=\ell_\eps$, let $r^*$ be the minimizing density and normalize the slack in \eqref{eq:response} by
\[
 b_\eps=\frac{q_\eps-\eps a}{\ell^2}.
\]
For $u>0$ and $b<A_N(u)$ we claim the volume bound
\begin{equation}\label{eq:slack_volume}
 N\lambda\{b_\eps>b\}
 \leq C\left(u^{-1}+[A_N(u)-b]^{d/2}\right).
\end{equation}
Consider two points of $\{b_\eps>b\}$ with the same midpoint. If $|w-w'|^2>2\ell^2[A_N(u)-b]$, the crossed sum exceeds $2\eps F(Nu)$. The section estimate in the proof of \eqref{eq:mintybnd} applies with threshold $Nu$ and radius $\ell\sqrt{2[A_N(u)-b]}$ since $N\ell^d=1$. Only the crossed densities enter that estimate, so it remains valid for negative $b$.

For $\pi=r\lambda$, define the pointwise residual
\[
 D(t)=\ell^{-2}\left[\eps(f(t)-f(r^*))-q_\eps(t-r^*)\right]\qquad(t\geq0).
\]
The response formula \eqref{eq:response} implies $D\geq0$ and $D(r^*)=0$. Upon integration, the marginal constraints cancel the potentials and the two separate quadratic terms. We obtain
\begin{equation}\label{eq:volume_residual}
 \int D(r)\dd\lambda=\delta_\eps(\pi),\qquad
 D'(t)=\frac{P(t)}{P(N)}-b_\eps\quad(t>0).
\end{equation}
Take $E_\eps=\{b_\eps>-1\}$ and $u=1$ in \eqref{eq:slack_volume}. On $E_\eps^c$ we have $D'(t)\geq1$ for $t>0$, so $D(r)\geq r$ by continuity at zero. Integration proves \eqref{eq:common_volume}.

\textup{(ii)} The sets $E_\eps$ eventually carry mass at least $1-\eta$ for any near-optimal family. For the reverse estimate assume the lower power bound and set $m^*(RN)=\pi_\eps^*\{r^*>RN\}$ for $R>1$. Apply \eqref{eq:general_lower} with $t=N$ and $u=RN$. The relations $\lambda\{r^*>N\}\leq1/N$ and $D_\eps(N,RN)=\ell^2[A_N(R)-1]$ imply
\[
 m^*(RN)^2\leq C\max\{N^{-1},[A_N(R)-1]^{-d/2}\}.
\]
The lower power bound now implies $\lim_{R\to\infty}\limsup_{\eps\downarrow0}m^*(RN)=0$.

For competitors, choose $L>1$ with $P(Lt)\geq2P(t)$ for all large $t$. For small $\eps$ restrict to $\{r>2L\max(N,r^*)\}$. If $r/2\leq t\leq r$, monotonicity gives
\[
 \frac{P(t)}{P(N)}\geq2\max\{1,P(r^*)/P(N)\}\geq 1+b_\eps,
\]
where $b_\eps\leq P(r^*)/P(N)$ even if $r^*=0$. Integrating the derivative in \eqref{eq:volume_residual} gives $D(r)\geq D(r/2)+r/2\geq r/2$ there. On the rest of $\{r>2LRN\}$ we have $r\leq2Lr^*$ and $r^*>RN$, so
\[
 \pi\{r>2LRN\}\leq2\delta_\eps(\pi)+2L m^*(RN).
\]
For a given near-optimal family and fixed $\eta$, choose $R$ large enough that the right side is less than $(1-\eta)/2$ for all small $\eps$. Any set carrying mass at least $1-\eta$ must then have volume at least $(1-\eta)/(4LRN)$.

\textup{(iii)}
If $\liminf_{t\to\infty}P(ct)/P(t)>1$ for some $c>1$, then $P(ct)\geq LP(t)$ eventually for some $L>1$. Iterating $\lfloor\log u/\log c\rfloor$ times and using monotonicity gives $P(ut)\geq L^{-1}u^{\log L/\log c}P(t)$ for $u\geq1$ and all large $t$. Thus failure of the lower power bound forces the liminf to equal one for every $c>1$. Choose $t_n\geq n$ with $P(n^2t_n)\leq(1+1/n)P(t_n)$ and $N_n=nt_n$ strictly increasing. On $[1/n,n]$, monotonicity confines $A_{N_n}$ to $[(1+1/n)^{-1},1+1/n]$. Set $\eps_n=[N_n^{2/d}P(N_n)]^{-1}$.

Fix $0<\kappa<1$. Take $b=1-\kappa$ and $u>1$ in \eqref{eq:slack_volume} and let $n\to\infty$, then $u\to\infty$. This gives
\[
 \limsup_{n\to\infty}N_n\lambda\{b_{\eps_n}>1-\kappa\}\leq C\kappa^{d/2}.
\]
Fix $\alpha>0$. Eventually $A_{N_n}(\alpha)\geq1-\kappa/2$. On $\{b_{\eps_n}\leq1-\kappa\}$ the derivative satisfies $D'(t)\geq\kappa/2$ for $t\geq\alpha N_n$, so $r\leq\alpha N_n+2D(r)/\kappa$. For $\pi=\pi_{\eps_n}$, integrate over $\{-1<b_{\eps_n}\leq1-\kappa\}\subset E_{\eps_n}$. Accounting also for $E_{\eps_n}^c$ by \eqref{eq:common_volume}, we find
\[
 \pi_{\eps_n}\{b_{\eps_n}\leq1-\kappa\}
 \leq C\alpha+(1+2/\kappa)\delta_{\eps_n}(\pi_{\eps_n}).
\]
Let $n\to\infty$ and then $\alpha\downarrow0$. The set $\{b_{\eps_n}>1-\kappa\}$ now carries mass tending to one, so $\limsup_n N_n v_\eta(\eps_n)\leq C\kappa^{d/2}$ for each fixed $\eta$. Sending $\kappa\downarrow0$ proves (iii).
\end{proof}

\ifdefined\Needspace\Needspace{9\baselineskip}\fi
\section{Microscopic limits}
\label{sec:microscopic_limits}
We now locate the mass relative to the graph of $T$ by expanding the transport gap at scale $\ell_\eps=N^{-1/d}$.

\subsection{Classical transport geometry}
We impose the following hypotheses in Section~\ref{sec:microscopic_limits} except in Sections~\ref{sec:relaxed_row} and~\ref{sec:recovery_marginals}, where the assumptions are stated separately.

\begin{assumption}[Penalty]\label{ass:penalty}
The function $f:[0,\infty)\to(-\infty,\infty]$ is proper, lower semicontinuous, convex and superlinear, finite, strictly convex and $C^1$ on $(0,\infty)$, with $a=f'(0+)>-\infty$.
\end{assumption}
The endpoint value satisfies $f(0)=\lim_{r\downarrow0}f(r)<\infty$.

\begin{assumption}[Geometry for microscopic limits]\label{ass:probgeom}
The supports $X,Y\subset\R^d$ are compact convex sets with nonempty interiors. The densities satisfy
\[
 0<c_0\leq\rho_0,\rho_1\leq C_0<\infty
\]
a.e. on $X$ and $Y$, respectively.
\end{assumption}

Let $\varphi,\varphi^*$ be continuous Brenier potentials conjugate on the closed supports \cite{Brenier}, so $\varphi(x)=\sup_{y\in Y}(x\cdot y-\varphi^*(y))$ on $X$ and similarly for $\varphi^*$ on $Y$. Write $T=\nabla\varphi$ and $S=\nabla\varphi^*$ for the transport maps and set $H=DT$ a.e. Define the transport gap
\begin{equation}\label{eq:gap}
 \Q(x,y)=\varphi(x)+\varphi^*(y)-x\cdot y.
\end{equation}
Every coupling $\pi$ satisfies $\int Q_0\dd\pi=\int c\dd\pi-\OT$. Write $\mathcal C=\{(x,y)\in X\times Y:Q_0(x,y)=0\}$ for the contact set. We prove the next lemma in Appendix~\ref{app:classical_geometry}.

\begin{lemma}\label{lem:classical_geometry}
Suppose Assumption~\ref{ass:probgeom} holds.

\textup{(i)} The maps $T:X\to Y$ and $S:Y\to X$ are inverse homeomorphisms that map interiors onto interiors and belong to $W^{1,1}$ there. The contact relation is $\mathcal C=\operatorname{graph}T$. For $\mu$-a.e. $x$ the map $T$ is differentiable at $x$ and $S$ at $T(x)$, with
\[
 H(x)=DT(x)\succ0,\qquad DS(T(x))=H(x)^{-1},\qquad
 \det H(x)=\frac{\rho_0(x)}{\rho_1(T(x))}.
\]
Both maps preserve Lebesgue null sets. For every Borel set $E\subset X$ we have
\begin{equation}\label{eq:transport_volume_distortion}
 \frac{c_0}{C_0}|E|\leq |T(E)|\leq\frac{C_0}{c_0}|E|
\end{equation}
with the analogous estimate for $S$.

\textup{(ii)} For a.e. $x\in X^\circ$ the gap satisfies
\begin{equation}\label{eq:localgap}
 \Q(x,T(x)+\ell z)/\ell^2\to z^\top H(x)^{-1}z/2
\end{equation}
locally uniformly in $z$ as $\ell\downarrow0$. In source coordinates $y=T(x+\ell\xi)$, the corresponding limit is $\xi^\top H(x)\xi/2$.

\textup{(iii)} With $C_Q=(2d)^d\omega_d C_0\sqrt{C_0/c_0}$ the sections satisfy
\begin{equation}\label{eq:gap_section_bound}
 \nu\{Q_0(x,\cdot)<u\}\leq C_Q u^{d/2}\quad(x\in X,\ u>0).
\end{equation}

\textup{(iv)} Extend the left side by zero if $x+\ell\xi\notin X$. For each $0<R<\infty$ we have
\begin{equation}\label{eq:pullback_gap_l1}
 \frac{Q_0(x,T(x+\ell\xi))}{\ell^2}
 \longrightarrow\frac12\xi^\top H(x)\xi\quad\text{in }L^1(\mu\otimes(\Leb|_{B_R})).
\end{equation}
\end{lemma}

Use Borel versions of the densities satisfying the stated bounds on their supports. Choose a Borel representative of $H$ with $H=I_d$ where differentiability in (i) fails. Write $\rho(x)=\rho_1(T(x))$ and denote the target and source quadratic forms by $\mathcal Q_x(z)=z^\top H(x)^{-1}z/2$ and $\mathcal Q_x^{\mathrm{src}}(\xi)=\xi^\top H(x)\xi/2$. Set
\[
 \sigma(x)=\rho(x)\sqrt{\det H(x)},\qquad L_\sigma(x)=2^{d/2}\omega_d\sigma(x).
\]
The determinant identity implies $\sigma(x)=\sqrt{\rho_0(x)\rho(x)}$ and $c_0\leq\sigma_-:=\operatorname*{ess\,inf}_\mu\sigma\leq\sigma\leq C_0$ a.e.

For each integer $j\geq1$, let $G_j$ consist of points $x\in X^\circ$ where $T$ is differentiable at $x$ and $S$ at $T(x)$. Both points must be at distance at least $j^{-1}$ from their respective boundaries. We also require $\|H(x)\|,\|H(x)^{-1}\|\leq j$ and
\begin{equation}\label{eq:regular_exhaustion}
 j^{-1}|v|^2\leq Q_0(x,T(x)+v)\leq j|v|^2\qquad(|v|\leq(2j)^{-1}).
\end{equation}
Continuity in the increment reduces the test to rational increments, so $G_j$ is Borel. The expansions in Lemma~\ref{lem:classical_geometry} imply $G_j\uparrow G$ with $\mu(G)=1$.

\subsection{Rescaling and slope limits}\label{sec:extended_slopes}
We use target coordinates for conditional displacement laws and source coordinates to recover both marginals. For $\ell>0$ set $\mathcal Z_\ell(x,y)=(x,z)$ and $\mathcal X_\ell(x,y)=(x,\xi)$, where $z=(y-T(x))/\ell$ and $\xi=(S(y)-x)/\ell$. Write $\rho_{1,\ell}(x,z)=\rho_1(T(x)+\ell z)$ and $\rho_{0,\ell}(x,\xi)=\rho_0(x+\ell\xi)$. Continuity of translations in $L^1(\R^d)$, the density bounds and $T_\#\mu=\nu$ imply for each finite $L$ that
\begin{equation}\label{eq:weight}
 \rho_{1,\ell}\to\rho,\qquad
 \rho_{0,\ell}\to\rho_0\qquad\text{in }L^1(\mu\otimes(\Leb|_{B_L})).
\end{equation}

Set $Q_\ell=Q_0/\ell^2$. The rescaled reference measures are
\[
 \begin{aligned}
 \Lambda_\ell^{\mathrm{pair}}&=\ell^{-d}\lambda,\\
 \Lambda_\ell&=(\mathcal Z_\ell)_\#\Lambda_\ell^{\mathrm{pair}},\\
 \Lambda_\ell^{\mathrm{src}}&=(\mathcal X_\ell)_\#\Lambda_\ell^{\mathrm{pair}}.
 \end{aligned}
\]
With respect to $\mu\otimes\Leb$ the measures $\Lambda_\ell$ and $\Lambda_\ell^{\mathrm{src}}$ have densities $\rho_{1,\ell}$ and $\rho_{0,\ell}$, respectively. Set $\Lambda_0(\dd x,\dd z)=\rho(x)\mu(\dd x)\dd z$ and write the rescaled gaps as
\[
 \widehat Q_\ell(x,z)=Q_\ell(x,T(x)+\ell z),\qquad
 \widehat Q_\ell^{\mathrm{src}}(x,\xi)=Q_\ell(x,T(x+\ell\xi)).
\]
We evaluate each gap on its rescaled domain and extend the source gap by zero when $x+\ell\xi\notin X$. For a feasible family with density $r_\eps$, write $N=N_\eps$ and $\ell=\ell_\eps$. Set
\[
 \begin{aligned}
 p_\eps(x,y)&=r_\eps(x,y)/N,&
 p_\ell(x,z)&=p_\eps(x,T(x)+\ell z),\\
 p_\ell^{\mathrm{src}}(x,\xi)&=p_\eps(x,T(x+\ell\xi)),&
 k_\ell(x,z)&=p_\ell(x,z)\rho_{1,\ell}(x,z).
 \end{aligned}
\]
The joint laws in target and source coordinates are $\Gamma_\eps=(\mathcal Z_\ell)_\#\pi_\eps=p_\ell\Lambda_\ell=k_\ell(\mu\otimes\Leb)$ and $(\mathcal X_\ell)_\#\pi_\eps=p_\ell^{\mathrm{src}}\Lambda_\ell^{\mathrm{src}}$, with densities extended by zero.

Subtract the tangent to the penalty at zero by setting $f_a(r)=f(r)-f(0)-ar$. The normalized slope introduced in Section~\ref{sec:effective_volume} has primitive
\begin{equation}\label{eq:act_norm}
 g_N(p)=\frac{f_a(Np)}{NP(N)}=\int_0^p A_N(v)\dd v,\qquad p\geq0.
\end{equation}

Write $E_\eps^{\mathrm{val}}=\ell_\eps^{-2}(\V_{f,\eps}-\OT-\eps[f(0)+a])$ for the normalized minimum and $\overline K_\eps=\ell_\eps^{-2}\int Q_0\dd\pi_\eps$ for the normalized excess transport cost. Equations \eqref{eq:gap} and \eqref{eq:act_norm} imply
\begin{equation}\label{eq:normalized_objective}
 \begin{aligned}
 \mathcal E_N(p_\eps)&:=\frac{\mathcal F_{f,\eps}(\pi_\eps)-\OT-\eps[f(0)+a]}{\ell^2}\\
 &=\int[Q_\ell p_\eps+g_N(p_\eps)]\dd\Lambda_\ell^{\mathrm{pair}}\\
 &=\int[\widehat Q_\ell p_\ell+g_N(p_\ell)]\dd\Lambda_\ell\\
 &=\int[\widehat Q_\ell^{\mathrm{src}}p_\ell^{\mathrm{src}}+g_N(p_\ell^{\mathrm{src}})]\dd\Lambda_\ell^{\mathrm{src}}\geq0.
 \end{aligned}
\end{equation}
Thus $\mathcal E_N(p_\eps)-E_\eps^{\mathrm{val}}=\delta_\eps(\pi_\eps)$, and near-optimality amounts to
\begin{equation}\label{eq:near_optimal}
 \mathcal F_{f,\eps}(\pi_\eps)-\V_{f,\eps}=o(\ell_\eps^2).
\end{equation}

To allow jumps and infinite values, let $\mathcal S$ consist of nondecreasing right-continuous functions $A:(0,\infty)\to[0,\infty]$ with $A(1-)\leq1\leq A(1)$. Equip $[0,\infty]$ with the topology induced by $\arctan$ and $\mathcal S$ with the metric
\[
 d_{\mathcal S}(A,\widetilde A)=\sum_{j=2}^\infty 2^{-j}\min\!\left(1,\int_{1/j}^{j}|\arctan A(p)-\arctan\widetilde A(p)|\dd p\right),
\]
with $\arctan(+\infty)=\pi/2$. Write $\mathcal A(P)$ for the cluster set of $A_N$ in this metric as $N\to\infty$.

For $A\in\mathcal S$, set $c_A=\sup\{p>0:A(p)<\infty\}\in[1,\infty]$ and define the convex primitive $g=g_A$ by
\begin{equation}\label{eq:extg}
 \begin{aligned}
 g(p)&=\int_0^p A(v)\dd v\quad(0\leq p<c_A),\\
 g(c_A)&=\lim_{p\uparrow c_A}g(p)\quad(c_A<\infty),\\
 g(p)&=+\infty\quad(p>c_A).
 \end{aligned}
\end{equation}
The initial and recession slopes of $g$ are
\[
 a_A=\lim_{p\downarrow0}A(p),\qquad b_A=\lim_{p\to\infty}A(p).
\]
We use $0\cdot\infty=0$ for extended nonnegative quantities. Right-continuity implies $A(c_A)=+\infty$ when $c_A<\infty$, even if $g(c_A)$ is finite.

We have $g_N'=A_N$ on $(0,\infty)$ and $g_N'(0+)=0$. The conjugates satisfy
\[
 R_N(s)=(g_N^*)'(s)=\begin{cases}
 N^{-1}P^{-1}(P(N)s),&s>0,\\
 0,&s\leq0.
 \end{cases}
\]
\begin{lemma}\label{lem:extended_slopes}
The space $(\mathcal S,d_{\mathcal S})$ is compact, and convergence is equivalent to convergence in $[0,\infty]$ at every continuity point of the limit.

Suppose $A_N\to A$ in $d_{\mathcal S}$ along $N=N_j\to\infty$. Then $g=g_A$ is proper, lower semicontinuous, convex and nonnegative, and $g_N\to g$ locally uniformly on $[0,c_A)$ and in the sense of epi-convergence on $[0,\infty)$. The slopes satisfy $0\leq a_A\leq1\leq b_A\leq\infty$, with $b_A=\infty$ if $c_A<\infty$.

On $(-\infty,b_A)$, the convergence $g_N^*\to g^*$ is locally uniform, and the responses satisfy $R_N\to R_A=(g^*)'_+$ at continuity points of $R_A$. The response $R_A$ is finite and nondecreasing on $(-\infty,b_A)$, vanishes for $s<a_A$ and is positive for $a_A<s<b_A$. If $b_A<\infty$, then $R_N(s)\to\infty$ for $s>b_A$.
\end{lemma}
\begin{proof}
Apply Helly's selection theorem to $\arctan A$ on compact subintervals and pass to a diagonal subsequence. The right-continuous representative of the limit retains the one-sided bounds at one. Dominated convergence then gives convergence in $d_{\mathcal S}$. Conversely, local $L^1$ convergence of the arctangents implies convergence at each continuity point by comparison with averages on either side.

Fix $0<K<c_A$. Convergence at a continuity point in $(K,c_A)$ bounds $A_N$ uniformly on $(0,K)$, so the primitives converge uniformly on $[0,K]$ by dominated convergence. At a finite endpoint, if $p_N\to c_A<\infty$, monotonicity implies $\liminf g_N(p_N)\geq g(q)$ for every $q<c_A$. Letting $q\uparrow c_A$ proves the lower bound at $g(c_A)$. When this value is finite, a diagonal sequence approaching the endpoint from below recovers it. If $p_N\to p>c_A$, the integral over a compact subinterval of $(c_A,p)$ diverges.

On a compact dual interval with upper endpoint $s_+<b_A$, choose a continuity point $K$ with $A(K)>s_+$. Eventually $A_N(K)>s_+$, so both conjugate suprema reduce to $[0,K]$. The lower bound for epi-convergence at cluster points of maximizers implies $\limsup_N g_N^*(s)\leq g^*(s)$. A recovery sequence at a maximizer of $sp-g(p)$ proves the reverse inequality. The uniform Lipschitz bound $K$ ensures uniform convergence.

Secant bounds for convex functions now imply convergence of the responses at continuity points. The objective $sp-g(p)$ is uniquely maximized at zero for $s<a_A$ and positive at small $p>0$ for $a_A<s<b_A$. If $b_A<\infty$ and $s>b_A$, then $A_N(K)\to A(K)\leq b_A<s$ at each continuity point $K$, forcing $R_N(s)\to\infty$.
\end{proof}

For $s<b_A$, the maximizers of $sv-g(v)$ on $[0,\infty)$ form a nonempty compact interval with largest element $R_A(s)$. For every $p>0$ the response satisfies
\[
 s<A(p)\ \Longrightarrow\ R_A(s)\leq p,\qquad
 s>A(p)\ \Longrightarrow\ R_A(s)>p.
\]
The one-sided derivatives of $sv-g(v)$ justify these comparisons for $p<c_A$. For $p\geq c_A$ with $c_A<\infty$, use $A(p)=\infty$ and $R_A(s)\leq c_A$.

\subsection{The conditional variational problem}\label{sec:relaxed_row}
Let $(X,\mu)$ be any probability space. Take $H$ to be a measurable symmetric positive definite $d\times d$ matrix field and $\rho$ a positive measurable function on $X$. Retain the form $\mathcal Q_x$ and weights $\sigma$ and $L_\sigma$.

At saturation ($h=b_A<\infty$), we account for any atom separately and set the density at the origin to zero. We interpret conjugate integrals at this endpoint by monotone convergence as $u\uparrow b_A$.

Fix $A\in\mathcal S$, a threshold $t>0$ and a finite height $h\leq b_A$. The inverse inequalities determine the superlevel set up to the origin and the null level $h-\mathcal Q_x=A(t)$. The change of variables $z=H(x)^{1/2}u$ and integration over the threshold give
\begin{align}
 \rho(x)\Leb\{z:R_A(h-\mathcal Q_x(z))>t\}&=L_\sigma(x)[h-A(t)]_+^{d/2},\label{eq:row_threshold_volume}\\
 I_{A,x}(h)&=\sigma(x)\int_{\R^d}R_A(h-|u|^2/2)\dd u\notag\\
 &=L_\sigma(x)\int_0^\infty[h-A(p)]_+^{d/2}\dd p,\quad h<b_A.\label{eq:act_capacity}
\end{align}
Here $[h-\infty]_+=0$. At a finite endpoint, monotone convergence gives $I_{A,x}(b_A)=\lim_{s\uparrow b_A}I_{A,x}(s)$, possibly infinite. We choose the height at which the diffuse mass reaches one or, failing that, the saturation height. Set
\begin{equation}\label{eq:ext_profile}
 \begin{gathered}
 h_A(x)=\inf\bigl(\{s<b_A:I_{A,x}(s)\geq1\}\cup\{b_A\}\bigr),\qquad
 p_x^A(z)=R_A(h_A(x)-\mathcal Q_x(z)),\\
 m_A(x)=1-\rho(x)\int p_x^A(z)\dd z,\qquad
 \mathcal P_x^A(\dd z)=\rho(x)p_x^A(z)\dd z+m_A(x)\delta_0(\dd z).
 \end{gathered}
\end{equation}
The diffuse mass at saturation is governed by the capacity
\begin{equation}\label{eq:saturation_capacity}
 \operatorname{Cap}_d(A)=
 \begin{cases}
  2^{d/2}\omega_d\displaystyle\int_0^\infty[b_A-A(p)]_+^{d/2}\dd p,&b_A<\infty,\\[2pt]
  +\infty,&b_A=\infty.
 \end{cases}
\end{equation}
Write $K_A(x)=\int\mathcal Q_x\dd\mathcal P_x^A$ and $\tau_A(x)=\operatorname*{ess\,sup}_{\mathcal P_x^A}\mathcal Q_x$.

\begin{lemma}\label{lem:relaxedrow}
Assume $\sigma_-:=\operatorname*{ess\,inf}_\mu\sigma>0$. For every $A\in\mathcal S$ the functions $h_A,m_A$ and $(x,z)\mapsto p_x^A(z)$ are measurable and \eqref{eq:ext_profile} defines a probability kernel. For $\mu$-a.e. $x$ the following hold.

\textup{(i)} The height satisfies the uniform bound
\[
 h_A(x)\leq 1+\tfrac12[\omega_d\sigma(x)]^{-2/d}\leq h_{\max}:=1+\tfrac12(\sigma_-\omega_d)^{-2/d}.
\]
The positivity set is $\{p_x^A>0\}=\{\mathcal Q_x<h_A(x)-a_A\}$ up to Lebesgue null sets, and $\supp\mathcal P_x^A\subset\{\mathcal Q_x\leq h_A(x)-a_A\}$. The mass at the origin is
\begin{equation}\label{eq:saturation_mass}
 m_A(x)=[1-\sigma(x)\operatorname{Cap}_d(A)]_+,
\end{equation}
with value zero for infinite capacity. The condition $m_A=0$ $\mu$-a.e. is equivalent to $\operatorname{Cap}_d(A)\geq\sigma_-^{-1}$. The conditional law is $\delta_0$ if and only if $A\equiv1$.

\textup{(ii)} The conditional law $\mathcal P_x^A$ uniquely minimizes
\begin{equation}\label{eq:rowrelax}
 \int \mathcal Q_x\dd\zeta+\rho(x)\int g(p)\dd z+b_A\zeta^\perp(\R^d)
\end{equation}
over probabilities $\zeta=p\rho(x)\dd z+\zeta^\perp$ with $\zeta^\perp\perp\Leb$, requiring $\zeta^\perp=0$ if $b_A=\infty$. Denote its minimum by $\mathcal E_{A,x}^*$.

\textup{(iii)} The minimum and relative height satisfy
\[
 \begin{aligned}
 \mathcal E_{A,x}^*&=h_A(x)-\rho(x)\int g^*(h_A(x)-\mathcal Q_x(z))\dd z
 =h_A(x)-2K_A(x)/d,\\
 \tau_A(x)&=h_A(x)-a_A.
 \end{aligned}
\]
\end{lemma}
\begin{proof}
\textup{(i)} On compact intervals of $h$ below $b_A$, the integrand in \eqref{eq:act_capacity} is bounded and supported in a fixed bounded interval of $p$. Dominated convergence shows that $I_{A,x}$ is finite and continuous there. It vanishes for $h\leq a_A$ and increases strictly on $(a_A,b_A)$.

Restricting the integral to $0<p<1$ gives $I_{A,x}(s)\geq 2^{d/2}\omega_d\sigma(x)(s-1)^{d/2}$ for $1<s<b_A$. At $s_x=1+\tfrac12[\omega_d\sigma(x)]^{-2/d}$ either $s_x\geq b_A$ or $I_{A,x}(s_x)\geq1$, so $h_A(x)\leq s_x\leq h_{\max}$.

Set $h=h_A(x)$ and write $p_x=p_x^A$ and $m=m_A(x)$. By continuity and strict increase on $(a_A,b_A)$, the infimum in \eqref{eq:ext_profile} is unchanged if we use only rational $s<b_A$ with $I_{A,x}(s)>1$ together with $b_A$. This proves measurability of $h$ and thus of $p_x$ and $m$. We also have $h>a_A$ whenever $a_A<b_A$.

Integrating \eqref{eq:row_threshold_volume} over the threshold gives $\rho(x)\int p_x\dd z=I_{A,x}(h)$ even at saturation. The diffuse mass equals $\min\{1,\sigma(x)\operatorname{Cap}_d(A)\}$ for finite $b_A$ and one otherwise. This proves \eqref{eq:saturation_mass}, and the criterion for the absence of an atom follows from the definition of $\sigma_-$.

If $A\equiv1$, then $h=a_A=1$, so $\mathcal P_x^A=\delta_0$ and $\tau_A=0$. Otherwise $a_A<b_A$, and the positivity range of $R_A$ shows that every shell just inside $\mathcal Q_x=h-a_A$ has positive mass. There is no mass outside, so $\tau_A=h-a_A>0$. The support therefore satisfies $|z|^2\leq2h_{\max}\|H(x)\|$.

\textup{(ii)} For $z\ne0$ put $s=h-\mathcal Q_x(z)<b_A$. Fenchel equality at $p_x(z)$ gives $0\leq g^*(s)=sp_x(z)-g(p_x(z))\leq h p_x(z)$, so $\rho(x)\int g^*(h-\mathcal Q_x)\dd z\leq h(1-m)\leq h$.

By Fenchel's inequality for the density and $\mathcal Q_x+b_A\geq h$ on the singular part, every competitor has energy at least $h-\rho(x)\int g^*(h-\mathcal Q_x)\dd z$. The law in \eqref{eq:ext_profile} attains this bound since Fenchel equality holds a.e. and $m>0$ requires $h=b_A<\infty$.

Equality determines the density a.e. because the preimage of each of the countably many nondifferentiability points of $g^*$ below $b_A$ is a null quadratic level set. Any nonzero singular part must be concentrated at the origin and requires saturation. Normalization fixes the remaining mass.

\textup{(iii)} Local absolute continuity of $g^*$ below $b_A$ and its vanishing below $a_A$ imply $g^*(h-t)=\int_t^\infty R_A(h-u)\dd u$ for $t>0$. With $\rho(x)\Leb\{\mathcal Q_x<t\}=2^{d/2}\omega_d\sigma(x)t^{d/2}$, Tonelli's theorem and radial integration give
\[
 \rho(x)\int g^*(h-\mathcal Q_x(z))\dd z
 =2^{d/2}\omega_d\sigma(x)\int_0^\infty t^{d/2}R_A(h-t)\dd t=\frac2d K_A(x),
\]
with zero cost at the atom.
\end{proof}

\ifdefined\Needspace\Needspace{5\baselineskip}\fi
\subsection{Marginal recovery}\label{sec:recovery_marginals}
Let $X$ be a compact convex body with probability measure $\mu=\rho_0\dd x$, where $\rho_0$ is bounded above and away from zero. Suppose $T:(X,\mu)\to(Y,\nu)$ is a bimeasurable measure-preserving bijection modulo null sets. Let $Q_0\geq0$ be measurable and $H$ an integrable measurable symmetric positive semidefinite field. We use the source coordinates of Section~\ref{sec:extended_slopes} with $S=T^{-1}$ and $\lambda=\mu\otimes\nu$. Set $M=\ell^{-d}$. Translation continuity implies \eqref{eq:weight} for $\rho_{0,\ell}$.

Contracting a fixed interior ball toward $x$ by the factor $r/(2\operatorname{diam}X)$ places it in $B_r(x)\cap X$ for $0<r<\operatorname{diam}X$. By the lower density bound there exist $c_X,r_X>0$ such that
\begin{equation}\label{eq:ball_mass}
 \mu(B_r(x)\cap X)\geq c_X r^d\qquad(x\in X,\ 0<r<r_X).
\end{equation}
For $0<b<2r_X$ let $\{C_i\}$ be the Voronoi partition of $X$ for a maximal $b$-separated net. The cells have diameter at most $2b$ and mass at least $c_X(b/2)^d$. Define the partition kernel
\begin{equation}\label{eq:partition_kernel}
 W_b(x,x')=\sum_i\frac{\one_{C_i}(x)\one_{C_i}(x')}{\mu(C_i)},\qquad
 \|W_b\|_\infty\leq C_X b^{-d},\qquad C_X=2^d/c_X.
\end{equation}
Its row integrals equal one, and it vanishes for $|x-x'|>2b$.

For a penalty $\psi$ and a source profile $p^{\mathrm{src}}(x,\xi)=p_x^{\mathrm{src}}(\xi)$, write
\[
 \mathcal E(p^{\mathrm{src}})=\int_X\rho_0(x)\int_{\R^d}\bigl[\mathcal Q_x^{\mathrm{src}}p_x^{\mathrm{src}}+\psi(p_x^{\mathrm{src}})\bigr]\dd\xi\,\mu(\dd x).
\]

For a density $r_\ell$ relative to $\lambda$, abbreviate $p=r_\ell/M$ and $p_\ell^{\mathrm{src}}(x,\xi)=p(x,T(x+\ell\xi))$, extended by zero off the scaled domain.

\begin{lemma}\label{lem:recovery}
In the setting above, suppose $\widehat Q_\ell^{\mathrm{src}}\to \mathcal Q_x^{\mathrm{src}}$ in $L^1(\mu\otimes(\Leb|_{B_R}))$ for every finite $R$ as $\ell\downarrow0$, possibly along a prescribed sequence. If a sequence is prescribed, all limits and eventual bounds in this lemma refer to it.

Let $c_{\max}\in(0,\infty]$. Suppose the continuous convex functions $\psi_\ell:[0,\infty)\to\R$ vanish at zero and converge locally uniformly on $[0,c_{\max})$ to a finite convex $\psi$. For finite $c_{\max}$ set $\psi(c_{\max})=\lim_{p\uparrow c_{\max}}\psi(p)$ (possibly infinite) and $\psi=+\infty$ beyond $c_{\max}$.

Let $p^{\mathrm{src}}$ be measurable, nonnegative, bounded, even in $\xi$, supported in a common bounded displacement set and of finite energy $\mathcal E(p^{\mathrm{src}})$. Suppose
\[
 p_x^{\mathrm{src}}\leq c_{\max},\qquad \rho_0(x)\int p_x^{\mathrm{src}}\dd\xi=1\quad\text{a.e.}
\]
Then there exist densities $r_\ell$ with $r_\ell\lambda\in\Pi(\mu,\nu)$ such that
\begin{gather}
 p_\ell^{\mathrm{src}}\rho_{0,\ell}\to p^{\mathrm{src}}\rho_0\quad\text{in }L^1(\mu\otimes\Leb),\label{eq:recovery_density}\\
 \limsup_{\ell\downarrow0}\int[Q_\ell p+\psi_\ell(p)]\dd\Lambda_\ell^{\mathrm{pair}}\leq\mathcal E(p^{\mathrm{src}}).\label{eq:recenergy}
\end{gather}
If $c_{\max}<\infty$, we can also require $p\leq c_{\max}$ $\lambda$-a.e. for all sufficiently small $\ell$.
\end{lemma}

\subsection{Microscopic convergence}\label{sec:microscopic_convergence}
Under Assumption~\ref{ass:probgeom}, pushing the second coordinate of $W_b(\mu\otimes\mu)$ forward by $T$ produces a coupling $\pi_b^{\mathrm{cell}}$ with density $W_b(x,S(y))$ relative to $\lambda$. Its transport gap satisfies
\begin{equation}\label{eq:partition_cost}
 \int Q_0\dd\pi_b^{\mathrm{cell}}\leq C b^2\int_X\operatorname{tr}H\dd x.
\end{equation}
Substitute $x'=x+b\xi$ in \eqref{eq:gap_segment_identity}. The Jacobian cancels $b^{-d}$ in the kernel bound, and $|\xi|\leq2$ on the support. Uniformity in $b$ follows from $\xi^\top H\xi\leq4\operatorname{tr}H$, the density bounds and translation invariance after extending $H$ by zero.

For a feasible $\pi_\eps=r_\eps\lambda$, write $\ell=\ell_\eps$ and let $\mathcal P_{\eps,x}(\dd z)=k_\ell(x,z)\dd z$ be the conditional displacement law at $\mu$-a.e. $x$. Define the normalized conditional quantities
\begin{equation}\label{eq:conditional_energies}
 \begin{aligned}
 \mathsf K_\eps(x)&=\ell^{-2}\int_Y Q_0(x,y)r_\eps(x,y)\nu(\dd y),\\
 \mathsf J_\eps(x)&=P(N)^{-1}\int_Y f_a(r_\eps(x,y))\nu(\dd y),\qquad
 \mathsf E_\eps(x)=\mathsf K_\eps(x)+\mathsf J_\eps(x).
 \end{aligned}
\end{equation}
Integration against $\mu$ gives the mean cost $\overline K_\eps$, the penalty $\mathcal E_N(p_\eps)-\overline K_\eps$ and the energy $\mathcal E_N(p_\eps)$.

For $A\in\mathcal S$ write $\Gamma_A(\dd x,\dd z)=\mu(\dd x)\mathcal P_x^A(\dd z)$ for the joint law and set $p^A(x,z)=p_x^A(z)$ and $k_A(x,z)=\rho(x)p^A(x,z)$. Denote the mass at zero displacement by $s_A=\int_Xm_A\dd\mu=\Gamma_A(X\times\{0\})$ and the mean energy and cost by $\overline E_A=\int_X\mathcal E_{A,x}^*\dd\mu$ and $\overline K_A=\int_XK_A\dd\mu$. The error $e_\ell(x)=\int_{\R^d}|k_\ell(x,z)-k_A(x,z)|\dd z$ compares the densities of the absolutely continuous parts of the conditional laws.

For probability measures on a metric space, write $d_{\mathrm{TV}}(\zeta,\widetilde\zeta)=\sup_B|\zeta(B)-\widetilde\zeta(B)|$ for total variation distance, with $B$ measurable. The bounded Lipschitz distance $d_{\mathrm{BL}}$ uses tests with supremum norm and Lipschitz constant at most one. Stable convergence with respect to the source means convergence against every bounded measurable $\Phi(x,z)$ continuous in $z$ for $\mu$-a.e. $x$.

\begin{theorem}\label{thm:microscopic_limits}
Under Assumptions~\ref{ass:penalty} and~\ref{ass:probgeom}, let $(\pi_\eps)$ be a feasible family satisfying \eqref{eq:near_optimal}. In (i)--(iii) take any subsequence $\eps_n\downarrow0$ along which $A_{N_{\eps_n}}\to A$ in $d_{\mathcal S}$.

\textup{(i)} The laws $\Gamma_\eps$ converge stably to $\Gamma_A$ with respect to the source. For $0<r<L<\infty$ the densities on the annulus satisfy
\begin{equation}\label{eq:density_limit}
 k_\ell\longrightarrow k_A\quad\text{in }L^1(\mu\otimes(\Leb|_{\{r<|z|<L\}})).
\end{equation}

\textup{(ii)} The conditional quantities satisfy
\begin{equation}\label{eq:conditional_energy_limit}
 (\mathsf E_\eps,\mathsf K_\eps,\mathsf J_\eps)
 \longrightarrow (\mathcal E_{A,\cdot}^*,K_A,\mathcal E_{A,\cdot}^*-K_A)
 \quad\text{in }L^1(\mu;\R^3).
\end{equation}
The normalized minimum and excess cost satisfy
\begin{equation}\label{eq:microscopic_value}
 (E_\eps^{\mathrm{val}},\overline K_\eps)\longrightarrow(\overline E_A,\overline K_A).
\end{equation}
For every $K>0$ we have
\[
 \int_{\{Q_0>K\ell_\eps^2\}}\frac{Q_0}{\ell_\eps^2}\dd\pi_\eps
 \longrightarrow \int_{\{\mathcal Q_x>K\}}\mathcal Q_x(z)\dd\Gamma_A(x,z),
\]
with the same limit if $>$ is replaced by $\geq$ on the left.

\textup{(iii)} The conditional errors satisfy
\[
 e_\ell,\quad d_{\mathrm{TV}}(\mathcal P_{\eps,\cdot},\mathcal P_\cdot^A)\longrightarrow m_A
 \qquad\text{in }L^1(\mu).
\]
We also have $\|k_\ell-k_A\|_{L^1(\mu\otimes\Leb)},\ d_{\mathrm{TV}}(\Gamma_\eps,\Gamma_A)\to s_A$ and $\int_Xd_{\mathrm{BL}}(\mathcal P_{\eps,x},\mathcal P_x^A)\dd\mu\to0$.

\textup{(iv)} The full family $(\Gamma_\eps)$ is weakly relatively compact as $\eps\downarrow0$, with cluster set $\{\Gamma_A:A\in\mathcal A(P)\}$. For every $K\geq h_{\max}$ the rescaled gap satisfies
\begin{equation}\label{eq:gap_tail}
 \int_{\{Q_0\geq K\ell_\eps^2\}}\frac{Q_0}{\ell_\eps^2}\dd\pi_\eps\longrightarrow0.
\end{equation}
\end{theorem}

\begin{proof}
\emph{Step 1.} For small $\ell$ choose $b=C_X^{1/d}\ell$ in \eqref{eq:partition_kernel}. The cell coupling has density at most $N$. Since $g_N(p)\leq p$ on $[0,1]$, its normalized penalty is at most one. The cost bound \eqref{eq:partition_cost} and near-optimality imply $\mathcal E_N(p_\eps)=O(1)$.

Take $L^2>jK$ and suppose $L\ell\leq(2j)^{-1}$. By \eqref{eq:regular_exhaustion} and convexity of $Q_0(x,\cdot)$ along rays from $T(x)$, we have $Q_0>K\ell^2$ on $\{x\in G_j,\ |y-T(x)|\geq L\ell\}$. Markov's inequality for the plan and \eqref{eq:gap_section_bound} for the reference measure imply
\begin{align*}
 \Gamma_\eps\{|z|>L\}&\leq C/K+\mu(X\setminus G_j),\\
 N\lambda\{Q_0<K\ell^2,\ |y-T(x)|>L\ell\}&\leq C_QK^{d/2}\mu(X\setminus G_j).
\end{align*}
The first estimate proves tightness by taking $K,j,L$ large in that order and then $\ell$ small. In the second, fix $K$ and let $\ell\downarrow0$, then $L\to\infty$ and finally $j\to\infty$ to obtain
\begin{equation}\label{eq:reference_tightness}
 \lim_{L\to\infty}\limsup_{\ell\to0}N\lambda\{Q_0<K\ell^2,\ |y-T(x)|>L\ell\}=0.
\end{equation}

\emph{Step 2.} Along the subsequence in (i), take a bounded measurable $u:X\to[0,\infty)$. Define the dual functional, the pointwise Fenchel--Young gap and its integral by
\begin{align*}
 \mathcal D_N(u)&=\int_X u\dd\mu-\int g_N^*(u-\widehat Q_\ell)\dd\Lambda_\ell,\\
 \mathcal G_\ell(u)&=g_N(p_\ell)-(u-\widehat Q_\ell)p_\ell+g_N^*(u-\widehat Q_\ell)\geq0,\\
 \mathcal R_N(u)&=\int\mathcal G_\ell(u)\dd\Lambda_\ell.
\end{align*}
Integrating and using the first marginal constraint, we obtain
\begin{equation}\label{eq:row_dual_residual}
 \mathcal E_N(p_\eps)=\mathcal D_N(u)+\mathcal R_N(u),\qquad \mathcal R_N(u)\geq0.
\end{equation}
Write $h=h_A$. If $b_A<\infty$, take $0<\alpha<b_A/2$ and set $h_\alpha=\min(h,b_A-\alpha)$. If $b_A=\infty$, set $h_\alpha=h$ for every $\alpha>0$.

For fixed admissible $\alpha$, Lemma~\ref{lem:extended_slopes} ensures that $g_N^*(h_\alpha-\widehat Q_\ell)$ is uniformly bounded and vanishes for $\widehat Q_\ell\geq h_{\max}$. Multiply by $\rho_{1,\ell}$ and extend by zero. Equations \eqref{eq:localgap} and \eqref{eq:weight} imply $L^1$ convergence on bounded displacement sets. By \eqref{eq:reference_tightness}, convergence holds in $L^1(\mu\otimes\Leb)$ with limit $\rho(x)g^*(h_\alpha-\mathcal Q_x)$. The dual values therefore satisfy
\[
 \mathcal D_N(h_\alpha)\to\mathcal D_A(h_\alpha):=\int_X\left[h_\alpha-\rho(x)\int g^*(h_\alpha-\mathcal Q_x)\dd z\right]\dd\mu.
\]
The nonnegative residual in \eqref{eq:row_dual_residual} implies $\liminf\mathcal E_N(p_\eps)\geq\mathcal D_A(h_\alpha)$. Since $h_\alpha\leq h$, the conditional conjugate integrals are bounded by $h_{\max}$ as in Lemma~\ref{lem:relaxedrow}(ii). As $\alpha\downarrow0$, we obtain $\mathcal D_A(h_\alpha)\to\overline E_A$ by monotone convergence in $z$ followed by bounded convergence in $x$.

For the upper bound set $p_x=p_x^A$ and $m=m_A$. Define the source profile $p_x^{\mathrm{src}}(\xi)=p_x(H(x)\xi)$. On $G_J$ the substitution $z=H(x)\xi$ preserves the diffuse mass $1-m(x)$ and its energy since $\rho(x)\det H(x)=\rho_0(x)$ a.e.

If $b_A=\infty$, then $m=0$ and the even source profile has unit conditional mass and uniformly bounded support on $G_J$. Its values are bounded by $R_A(h_{\max})\leq c_A$. Comparing with $p=0$ in the maximization of $h_{\max} p-g(p)$, we find $g(R_A(h_{\max}))\leq h_{\max} R_A(h_{\max})<\infty$.

When $b_A<\infty$, we truncate the source profile at $K$ and distribute the discarded mass and any atom uniformly over $B_\delta$. The modified profile is
\[
 p_{x,K,\delta}^{\mathrm{src}}(\xi)=\min(p_x^{\mathrm{src}}(\xi),K)+
 \frac{1-\rho_0(x)\int\min(p_x^{\mathrm{src}},K)\dd\xi}{\rho_0(x)|B_\delta|}\one_{B_\delta}(\xi).
\]
On $G_J$ the truncation loss $e_K(x)=\rho_0(x)\int(p_x^{\mathrm{src}}-K)_+\dd\xi\leq1$ tends to zero a.e. and in $L^1(\mu|_{G_J})$. Truncation cannot increase the diffuse energy. Restoring $m+e_K\leq1$ costs at most $J\delta^2/2$ in transport and $b_A(m+e_K)$ in penalty since $g(p+u)-g(p)\leq b_Au$. Subtracting the original atomic cost $b_A m$ leaves an excess of at most $J\delta^2/2+b_A e_K(x)$.

In both cases take $\one_{B_R}/(\rho_0|B_R|)$ on $X\setminus G_J$, choosing $R$ large enough that the density is at most $1/2$. Its energy is bounded by the integrable function $C(1+\operatorname{tr}H)$. The gap and penalty convergence in Lemmas~\ref{lem:classical_geometry} and \ref{lem:extended_slopes} allow us to apply Lemma~\ref{lem:recovery} with $(\psi_\ell,\psi,c_{\max})=(g_N,g,c_A)$.

With the profile fixed, take the upper limit along the given subsequence. If $b_A<\infty$, let $K\to\infty$ and then $\delta\downarrow0$. In both cases let $J\to\infty$ last. By near-optimality the same upper bound holds for the original family. Together with the lower bound this proves convergence of its energy to $\overline E_A$.

By \eqref{eq:row_dual_residual}, at fixed admissible $\alpha$ we have $\mathcal R_N(h_\alpha)\to\overline E_A-\mathcal D_A(h_\alpha)$. Thus
\begin{equation}\label{eq:row_residual_limit}
 \mathcal E_N(p_\eps)\to\overline E_A,\qquad
 \lim_{\alpha\downarrow0}\limsup_{\ell\downarrow0}\mathcal R_N(h_\alpha)=0.
\end{equation}
\emph{Step 3.} We remove the truncation away from the origin. Fix $0<r<L$. Set $D_{r,L}=\{z:r<|z|<L\}$ and $D=G_j\times D_{r,L}$. For small $\ell$ we have $\rho_{1,\ell}\geq c_0$ a.e. on $D$ and $r^2/j\leq\widehat Q_\ell\leq jL^2$. Both $v_{\ell,\alpha}=h_\alpha-\widehat Q_\ell$ and $v_\ell=h-\widehat Q_\ell$ lie in a fixed compact interval $I\subset(-\infty,b_A)$. Uniform convergence on a slightly larger compact subinterval bounds the Lipschitz constants of $g_N^*$ on $I$ by convexity.

Since $p_\ell\geq0$ and $0\leq h-h_\alpha\leq\alpha$, we have $\mathcal G_\ell(h)-\mathcal G_\ell(h_\alpha)=-(h-h_\alpha)p_\ell+g_N^*(v_\ell)-g_N^*(v_{\ell,\alpha})\leq C\alpha$. Integration and Step~2 at fixed $\alpha$ imply
\[
 \limsup_{\ell\downarrow0}\int_{G_j\times D_{r,L}}\mathcal G_\ell(h)\dd\Lambda_\ell
 \leq\overline E_A-\mathcal D_A(h_\alpha)+C_{j,r,L}\alpha.
\]
Letting $\alpha\downarrow0$ and using $\rho_{1,\ell}\geq c_0$ on $D$, we obtain $\mathcal G_\ell(h)\to0$ in $L^1(D,\mu\otimes\Leb)$.

Here $v_\ell\to v=h-\mathcal Q_x$ a.e. For convex $b$ write $D_\delta^+b(s)=[b(s+\delta)-b(s)]/\delta$ and $D_\delta^-b(s)=[b(s)-b(s-\delta)]/\delta$. With $\delta>0$, Fenchel's inequality at $v_\ell\pm\delta$ bounds $p_\ell$ by
\[
 D_\delta^-g_N^*(v_\ell)-\mathcal G_\ell(h)/\delta\leq p_\ell
 \leq D_\delta^+g_N^*(v_\ell)+\mathcal G_\ell(h)/\delta.
\]
The secants of $g^*$ at $v$ bracket $p^A=R_A(v)$. Fix $0<\delta<r^2/(2j)$. Since $v_\ell+\delta\leq b_A-r^2/(2j)$ when $b_A<\infty$, all arguments stay in a compact subinterval of $(-\infty,b_A)$. Uniform convergence of the conjugates there implies convergence of the secants on $D$ in $L^1$ by dominated convergence. The residual estimate gives
\[
 \limsup_{\ell\downarrow0}\int_D|p_\ell-p^A|\dd\mu\dd z
 \leq\int_D(D_\delta^+-D_\delta^-)g^*(v)\dd\mu\dd z.
\]
The argument in Lemma~\ref{lem:relaxedrow}(ii) shows that $g^*$ is differentiable at $v$ for a.e. $(x,z)\in D$. The secant difference is uniformly bounded and tends to zero a.e. as $\delta\downarrow0$. Dominated convergence proves $p_\ell\to p^A$ in $L^1(D,\mu\otimes\Leb)$.

By \eqref{eq:weight} and boundedness of the weights and $p^A$ on $D$, we have $k_\ell\to k_A$ there in $L^1$. Outside $G_j$ the integrated error is at most $2\mu(X\setminus G_j)$. Let $j\to\infty$ to obtain \eqref{eq:density_limit}.

Let $\Phi(x,z)$ be bounded and measurable, continuous in $z$ for a.e. $x$, and zero for exceptional source points. Set $\omega_\Phi(x,r)=\sup_{|z|\leq r}|\Phi(x,z)-\Phi(x,0)|$ and $\delta_\ell(r,L)=\int_{X\times D_{r,L}}|k_\ell-k_A|\dd\mu\dd z$. Both laws have unit conditional mass, so we may subtract $\Phi(x,0)$ before splitting the integrals at radii $r,L$. Then
\begin{equation}\label{eq:microscopic_test_bound}
 \begin{aligned}
 \left|\int\Phi\dd(\Gamma_\eps-\Gamma_A)\right|
 &\leq 2\int_X\omega_\Phi(x,r)\dd\mu+2\|\Phi\|_\infty\delta_\ell(r,L)\\
 &\quad+2\|\Phi\|_\infty(\Gamma_\eps+\Gamma_A)\{|z|>L\}.
 \end{aligned}
\end{equation}
Spheres of positive radius are null for both laws. Multiplying $\Phi$ by the sign of the difference of its two conditional integrals at each $x$ gives the same bound for the mean absolute difference of these integrals. For the bounded Lipschitz distance, apply the same decomposition at each $x$ and take the supremum before integrating in $x$, using $\omega_\Phi(x,r)\leq r$ and $\|\Phi\|_\infty\leq1$. Letting $\ell\downarrow0$, then $L\uparrow\infty$ and $r\downarrow0$, proves (i) and convergence in mean for the bounded Lipschitz distance.

\emph{Step 4.} Since $g_N,g_N^*\geq0$, we have $\mathcal G_\ell(h_\alpha)\geq(\widehat Q_\ell-h_{\max})p_\ell$. For $K>h_{\max}$ this implies
\[
 \int_{\{\widehat Q_\ell>K\}}\widehat Q_\ell\dd\Gamma_\eps
 \leq\frac{K}{K-h_{\max}}\mathcal R_N(h_\alpha).
\]
Taking the upper limit as $\ell\downarrow0$ in this estimate and then letting $\alpha\downarrow0$, we see from \eqref{eq:row_residual_limit} that the tail cost tends to zero.

For $M>h_{\max}$, the test $\Phi(x,z)=\min\{\mathcal Q_x(z),M\}$ is bounded and continuous in $z$. The conditional form of \eqref{eq:microscopic_test_bound} therefore gives convergence of its conditional integrals in $L^1(\mu)$.

The truncated gap $\min\{\widehat Q_\ell,M\}$ can replace $\Phi$ under $\Gamma_\eps$ with an error of $o(1)$ in this norm. On $|z|\leq L$ use the supremum of the absolute difference if $\operatorname{dist}(T(x),\partial Y)>\ell L$, and $M$ otherwise. This bound tends to zero for $\mu$-a.e. $x$ by \eqref{eq:localgap} and $T(x)\in Y^\circ$. Dominated convergence in $x$ controls the ball and tightness its complement. The tail estimate and $\mathcal Q_x\leq h_{\max}$ almost surely under $\Gamma_A$ now imply $\mathsf K_\eps\to K_A$ in $L^1(\mu)$.

For the conditional energy, set
\[
 d_{N,\alpha}(x)=h_\alpha(x)-\int g_N^*(h_\alpha(x)-\widehat Q_\ell(x,z))\rho_{1,\ell}(x,z)\dd z
\]
and define $d_{A,\alpha}$ analogously with $g^*,\mathcal Q_x,\rho(x)$. For fixed $\alpha$, integrate in $z$ and apply the $L^1$ estimate from Step~2 to obtain $d_{N,\alpha}\to d_{A,\alpha}$ in $L^1(\mu)$. The Fenchel--Young inequality gives $\mathsf E_\eps-d_{N,\alpha}\geq0$ with integral $\mathcal R_N(h_\alpha)$. Since $d_{A,\alpha}\leq\mathcal E_{A,\cdot}^*$, the triangle inequality and the residual limit at fixed $\alpha$ imply
\[
 \limsup_{\eps\downarrow0}\|\mathsf E_\eps-\mathcal E_{A,\cdot}^*\|_{L^1(\mu)}
 \leq2\bigl[\overline E_A-\mathcal D_A(h_\alpha)\bigr]\longrightarrow0
 \quad(\alpha\downarrow0).
\]
Subtracting the conditional cost from the energy proves the penalty limit in \eqref{eq:conditional_energy_limit}. Integration against $\mu$ and near-optimality then imply \eqref{eq:microscopic_value}.

The same truncation with bounded continuous tests proves weak convergence of the rescaled gap laws. Positive quadratic levels are null under the limit, and the tail estimate justifies removing the truncation for either inequality in (ii).

Set $b_\ell(x)=\int(k_A-k_\ell)_+\dd z$. Convergence on annuli and integrability of $k_A$ imply $b_\ell\to0$ in $L^1(\mu)$. The conditional masses of $k_\ell$ and $k_A$ are $1$ and $1-m_A(x)$, respectively, so
\[
 e_\ell(x)=m_A(x)+2b_\ell(x),\qquad d_{\mathrm{TV}}(\mathcal P_{\eps,x},\mathcal P_x^A)=m_A(x)+b_\ell(x).
\]
Integration and the identity $d_{\mathrm{TV}}(\Gamma_\eps,\Gamma_A)=(\int_Xe_\ell\dd\mu+s_A)/2$ complete (iii).

For (iv), tightness, slope compactness and (i) identify each cluster point as some $\Gamma_A$. Conversely, each slope limit along $N_j$ occurs at $\eps_j=[N_j^{2/d}P(N_j)]^{-1}$. The limiting tail in (ii) vanishes for $K\geq h_{\max}$ since $\mathcal Q_x\leq h_{\max}$ $\Gamma_A$-a.e. The subsequence criterion now proves \eqref{eq:gap_tail} for the full family.
\end{proof}

\subsection{Local profiles along the full family}\label{sec:local_approximation}
At each scale $N$ the unit mass constraint determines the height $h_N(x)$ and the local reference profile
\begin{equation}\label{eq:finite_scale_profile}
 \rho(x)\int_{\R^d}R_N(h_N(x)-\mathcal Q_x(z))\dd z=1,
 \qquad
 \widehat{\mathcal P}_{N,x}(\dd z)=\rho(x)R_N(h_N(x)-\mathcal Q_x(z))\dd z.
\end{equation}
The law $\widehat\Gamma_N=\mu(\dd x)\widehat{\mathcal P}_{N,x}(\dd z)$ fixes only the source marginal. Let $\widehat E_N(x),\widehat K_N(x)$ be the conditional energy and cost for $g_N$. Lemma~\ref{lem:relaxedrow} implies $h_N\leq h_{\max}$ and $\widehat E_N=h_N-2\widehat K_N/d$.

\begin{proposition}\label{prop:local_approximation}
Under the assumptions of Theorem~\ref{thm:microscopic_limits}, let $\eps\downarrow0$ with $N=N_\eps$. Then
\begin{align}
 \int_X d_{\mathrm{BL}}(\mathcal P_{\eps,x},\widehat{\mathcal P}_{N,x})\dd\mu&\longrightarrow0,\label{eq:local_profile_bl}\\
 \|\mathsf E_\eps-\widehat E_N\|_{L^1(\mu)}+
 \|\mathsf K_\eps-\widehat K_N\|_{L^1(\mu)}&\longrightarrow0.\label{eq:local_profile_energy}
\end{align}
In particular we have $E_\eps^{\mathrm{val}}-\int\widehat E_N\dd\mu\to0$ and $\overline K_\eps-\int\widehat K_N\dd\mu\to0$. If $s_A=0$ for every $A\in\mathcal A(P)$, then
\begin{equation}\label{eq:local_profile_tv}
 d_{\mathrm{TV}}(\Gamma_\eps,\widehat\Gamma_N)
 =\int_X d_{\mathrm{TV}}(\mathcal P_{\eps,x},\widehat{\mathcal P}_{N,x})\dd\mu
 \longrightarrow0.
\end{equation}
\end{proposition}
\begin{proof}
From any sequence $\eps\downarrow0$ extract a subsequence with $A_N\to A$. Fix $x$ where the geometric quantities are defined. For $u<b_A$ choose a continuity point $K$ of $A$ with $A(K)>u$. In \eqref{eq:act_capacity} the integrands $[u-A_N(p)]_+^{d/2}$ are eventually supported in $[0,K]$ and bounded by $u_+^{d/2}$. Dominated convergence gives $I_{A_N,x}(u)\to I_{A,x}(u)$.

If $b_A<\infty$ and $u>b_A$, then $I_{A_N,x}(u)\to\infty$ by Fatou's lemma since $[u-A(p)]_+^{d/2}\geq(u-b_A)^{d/2}$ on $(0,\infty)$. Given $u_1<h_A(x)<u_2$ with $u_2\ne b_A$, strict increase on $(a_A,b_A)$ and these limits ensure $I_{A_N,x}(u_1)<1<I_{A_N,x}(u_2)$ for all large indices. This proves $h_N(x)\to h_A(x)$.

For a.e. $z\ne0$ the argument $s=h_A(x)-\mathcal Q_x(z)$ is a continuity point of $R_A$ below $b_A$. Applying Lemma~\ref{lem:extended_slopes} at continuity points on either side of $s$ and using monotonicity, we obtain $R_N(h_N(x)-\mathcal Q_x(z))\to R_A(s)$. On compact annuli the arguments stay in a compact subinterval of $(-\infty,b_A)$ for large $N$, so the responses are uniformly bounded. All profiles are supported in $\{\mathcal Q_x\leq h_{\max}\}$. Dominated convergence on annuli identifies the limit away from zero. Unit mass fixes the remaining mass at zero, proving weak convergence to $\mathcal P_x^A$.

The costs converge by the common support bound, and the energies converge by Lemma~\ref{lem:relaxedrow}(iii). Both are bounded by $h_{\max}$ and the bounded Lipschitz distances by two. Dominated convergence in $x$ therefore applies to the local profiles. Comparing both conditional laws with their common limit by the triangle inequality and Theorem~\ref{thm:microscopic_limits} proves \eqref{eq:local_profile_bl}--\eqref{eq:local_profile_energy} along this subsequence. If $s_A=0$, the limiting densities have unit mass a.e., so Scheff\'e's lemma also gives convergence of the local profiles in total variation. The subsequence criterion extends \eqref{eq:local_profile_bl}--\eqref{eq:local_profile_energy} to the full family. The same comparison in total variation proves \eqref{eq:local_profile_tv} if $s_A=0$ for every $A\in\mathcal A(P)$.
\end{proof}

\section{Growth classifications and mass concentration}\label{sec:classification}
\subsection{Microscopic uniqueness}\label{sec:uniqueness}
For $\beta>0$ set $B_{\beta,d}=\int_{B_1}(1-|u|^2)^{1/\beta}\dd u$ and
\[
 h_\beta(x)=\bigl[2^{d/2}\sigma(x) B_{\beta,d}\bigr]^{-1/(d/2+1/\beta)},\qquad
 h_\infty(x)=\tfrac12[\omega_d\sigma(x)]^{-2/d}.
\]

For an eventually positive function $L$, write $L\in\RV_\alpha$ if $L(ct)/L(t)\to c^\alpha$ as $t\to\infty$ for every $c>0$. This is regular variation of index $\alpha$, called slow variation for $\alpha=0$. Rapid variation of $P$ means $P(ct)/P(t)\to\infty$ for every $c>1$, equivalently $P(ct)/P(t)\to0$ for every $0<c<1$.

\ifdefined\Needspace\Needspace{7\baselineskip}\fi
\begin{theorem}\label{thm:uniqueness}
Under Assumptions~\ref{ass:penalty} and~\ref{ass:probgeom}, fix a feasible family $(\pi_\eps)$ satisfying \eqref{eq:near_optimal}. The following are equivalent.
\begin{enumerate}[label=\textup{(\roman*)}]
\item The microscopic laws $\Gamma_\eps$ converge weakly as $\eps\downarrow0$.
\item The normalized slopes $A_N$ converge in $d_{\mathcal S}$ as $N\to\infty$.
\item Either $P\in\RV_\beta$ for some $\beta\in[0,\infty)$ or $P$ is rapidly varying.
\end{enumerate}
In this case the limiting slope and conditional law are given for $\mu$-a.e. $x$ by
\begin{equation}\label{eq:activation_trichotomy}
 (A(p),\mathcal P_x^A(\dd z))=
 \begin{cases}
 (1,\delta_0(\dd z)), & P\in\RV_0,\\[2pt]
 (p^\beta,\rho(x)(h_\beta(x)-\mathcal Q_x(z))_+^{1/\beta}\dd z), & P\in\RV_\beta,\ \beta>0,\\[2pt]
 (A_\infty(p),\rho(x)\one_{\{\mathcal Q_x(z)<h_\infty(x)\}}\dd z), & P\text{ rapidly varying},
 \end{cases}
\end{equation}
where $A_\infty(p)=0$ for $0<p<1$ and $A_\infty(p)=+\infty$ for $p\geq1$. The value at the jump is fixed by right-continuity.
Theorem~\ref{thm:microscopic_limits}(i)--(iii) holds along the full family. The mass $s_A$ is one under slow variation and zero otherwise.
\end{theorem}

\begin{proof}
The balance relation identifies the limit $N\to\infty$ with $\eps\downarrow0$. Under (iii) the normalized slope $A_N$ converges at each continuity point of the slope in \eqref{eq:activation_trichotomy}. This proves (ii), which implies (i) by Theorem~\ref{thm:microscopic_limits}(iv).

\emph{Step 1.} Assume (i). By Theorem~\ref{thm:microscopic_limits}(iv), all slope limits $A\in\mathcal A(P)$ induce the same joint law. We first identify the part of the response determined by this law.

If the common law is $\mu(\dd x)\delta_0(\dd z)$, Lemma~\ref{lem:relaxedrow}(i) forces every slope limit to satisfy $A\equiv1$. Compactness then implies slow variation.

Otherwise $a_A<b_A$ for every slope limit by Lemma~\ref{lem:relaxedrow}. Disintegration identifies the relative height $\tau_A=\tau>0$ $\mu$-a.e. for each $A$. Fix $0<L<\operatorname*{ess\,sup}_{\mu}\tau(x)$. For two limits $A,\widetilde A$, choose a set of full measure on which their conditional laws agree. Put
\[
 \begin{aligned}
 B_A(p)&=A(p)-a_A,& \theta_A&=\sup\bigl(\{p>0:A(p)=a_A\}\cup\{0\}\bigr),\\
 \widehat R_A(s)&=R_A(a_A+s),& &0<s<b_A-a_A,
 \end{aligned}
\]
with the same notation for $\widetilde A$.

Choose $x$ in this set with $\tau(x)>L$. The densities of the absolutely continuous parts of the two conditional laws agree a.e. in $z$. The pushforward of Lebesgue measure by $\mathcal Q_x$ has strictly positive density on $(0,\infty)$, so the shifted responses agree for a.e. $s=\tau(x)-\mathcal Q_x(z)$ in $(0,L)$. By right-continuity they agree throughout this interval. Since $L$ was arbitrary, we obtain
\begin{equation}\label{eq:onset_identification}
 \widehat R_A(s)=\widehat R_{\widetilde A}(s)\qquad (0<s<\operatorname*{ess\,sup}_{\mu} \tau(x)).
\end{equation}

Since $h_A\leq b_A$ and $h_{\widetilde A}\leq b_{\widetilde A}$, the cutoff $L$ lies below $b_A-a_A$ and $b_{\widetilde A}-a_{\widetilde A}$. The inverse inequalities of Section~\ref{sec:extended_slopes} on $0<s<L$ imply for $p>0$ that
\begin{equation}\label{eq:inverse_response}
 \min\{B_A(p),L\}=\inf\bigl(\{s\in(0,L):\widehat R_A(s)>p\}\cup\{L\}\bigr).
\end{equation}
By \eqref{eq:onset_identification}, the truncation $\min\{B_A,L\}$ is common to all slope limits. In particular, the initial plateaus have the same endpoint $\theta_A$.

\emph{Step 2.} Let $A_{N_j}\to A$. For any fixed $c>0$ we have
\begin{equation}\label{eq:act_covariance}
 A_{cN_j}(p)=\frac{A_{N_j}(cp)}{A_{N_j}(c)},\qquad c>0.
\end{equation}
At each continuity point $c$ of $A$ with $0<A(c)<\infty$, the slopes converge in $d_{\mathcal S}$ to $A^{(c)}(p)=A(cp)/A(c)$, with initial value $a_A/A(c)$ and plateau endpoint $\theta_A/c$.

Suppose $\theta_A>0$. Since $a_A<b_A$, the common endpoint $\theta_A$ is finite. Any continuity point $c\ne1$ with $0<A(c)<\infty$ would move this endpoint to $\theta_A/c\ne\theta_A$. Such a point exists in $(0,\theta_A)$ if $a_A>0$ and in $(\theta_A,c_A)$ if $\theta_A<c_A$. We conclude that $a_A=0$ and $\theta_A=c_A$.
The one-sided bounds at one now force $\theta_A=c_A=1$. Every slope limit is zero on $(0,1)$ and infinite on $[1,\infty)$ by right-continuity. Applying the subsequence criterion at $p\ne1$ proves rapid variation.

Suppose instead that $\theta_A=0$. If $c_A<\infty$, choose $c>c_A$. The denominator in \eqref{eq:act_covariance} diverges. For $cp<c_A$, a continuity point between $cp$ and $c_A$ provides a uniform bound on the numerator. Every subsequential limit of $A_{cN_j}$ then vanishes at its continuity points in $(0,c_A/c)$ and, by right-continuity, throughout that interval. This contradicts $\theta_A=0$. All slope limits in this case are finite and strictly positive on $(0,\infty)$.

\emph{Step 3.} Since $B_A(0+)=0$, choose $p_*>0$ with $B_A(p)<L$ for $0<p<p_*$. At each continuity point $c>0$ of $A$ the common truncation implies $B_{A^{(c)}}(p)=B_A(p)$ on this range. Using \eqref{eq:act_covariance} and extending in $c$ by right-continuity, we obtain
\begin{equation}\label{eq:local_shifted_covariance}
 B_A(cp)=A(c)B_A(p)\qquad(0<p<p_*,\ c>0).
\end{equation}
For $c,p>0$ choose $0<r<p_*/\max\{1,p\}$. Applying \eqref{eq:local_shifted_covariance} at $r$ and $pr$ gives
\[
 A(cp) B_A(r)=B_A(cpr)=A(c)B_A(pr)=A(c)A(p)B_A(r).
\]
Since $\theta_A=0$, cancellation of $B_A(r)>0$ proves multiplicativity. The nondecreasing additive function $v\mapsto\log A(e^v)$ is linear, so $A(p)=p^\beta$. The case $\beta=0$ would concentrate the law at zero displacement. The exponent is therefore positive, and equality of the responses $s^{1/\beta}$ on $(0,L)$ determines it uniquely. Helly compactness now implies $P(Np)/P(N)\to p^\beta$ for every $p>0$, proving (i)$\Rightarrow$(iii).

The first two primitives are $g(p)=p$ and $g(p)=p^{1+\beta}/(1+\beta)$. In the third case $g=0$ on $[0,1]$ and $g=+\infty$ beyond one. Substituting $z=\sqrt{2h}\,H(x)^{1/2}u$ in Lemma~\ref{lem:relaxedrow} normalizes the laws in \eqref{eq:activation_trichotomy}. Uniqueness of the slope limit extends Theorem~\ref{thm:microscopic_limits}(i)--(iii) to the full family.
\end{proof}

Under the equivalent conditions of Theorem~\ref{thm:uniqueness}, the value and cost limits are
\begin{equation}\label{eq:activation_energy_constants}
 \lim_{\eps\downarrow0}(E_\eps^{\mathrm{val}},\overline K_\eps)=
 \begin{cases}
 (1,0), & P\in\RV_0,\\[2pt]
 \dfrac{\int_X h_\beta\dd\mu}{d\beta+2\beta+2}(d\beta+2,d\beta), & P\in\RV_\beta,\ \beta>0,\\[5pt]
 \dfrac{d\int_X h_\infty\dd\mu}{d+2}(1,1), & P\text{ rapidly varying}.
 \end{cases}
\end{equation}
For a conditional density proportional to $(h-\mathcal Q_x)^\gamma\one_{\{\mathcal Q_x<h\}}$ with $\gamma\geq0$, radial integration gives $\mathcal Q_x/h\sim\mathrm{Beta}(d/2,1+\gamma)$ and $K_A(x)=dh/(d+2+2\gamma)$. Here $\gamma=1/\beta$ for $\beta>0$ and $\gamma=0$ under rapid variation. The point mass has $K_A=0$. In all cases $\mathcal E_{A,x}^*=h_A-2K_A/d$.

For $f(r)=r^m/m$ with $m=1+\beta$, the cost $|x-y|^2$ and penalty $\delta\int r^m\,\dd\lambda$ used in \cite{CGN} lead to an optimal value of $2\V_{f,\eps}$ at $\eps=m\delta/2$. With this normalization the value asymptotic in \eqref{eq:activation_energy_constants} agrees with \cite[Theorem~2.1]{CGN} under the common hypotheses.

\subsection{Mass and volume profiles}\label{sec:mass_profiles}
For $t>0$, define the volume and mass profiles
\begin{equation}\label{eq:positive_profiles_def}
 \begin{aligned}
 J_A(t)&=\Lambda_0\{p^A>t\}
 =\int_X L_\sigma(x)[h_A(x)-A(t)]_+^{d/2}\dd\mu,\\
 \mathcal M_A(t)&=s_A+\int_{\{p^A>t\}}p^A\dd\Lambda_0
 =s_A+tJ_A(t)+\int_t^\infty J_A(u)\dd u.
 \end{aligned}
\end{equation}
The first identity follows from \eqref{eq:row_threshold_volume} and the second from layer-cake integration. Both profiles are right-continuous, and $J_A(t)\leq1/t$. Their downward jumps have sizes $\Lambda_0\{p^A=t\}$ and $t\Lambda_0\{p^A=t\}$, respectively. To account for levels of positive volume, we use two convex functions of the threshold, together with the limiting mass curve and its generalized inverse. For $t,v\geq0$ and $0<q<1$ set
\begin{align*}
 L_\ell(t)&=\int(p_\ell-t)_+\dd\Lambda_\ell,&
 L_A(t)&=s_A+\int(p^A-t)_+\dd\Lambda_0,\\
 C_A(v)&=s_A+\sup_{\Lambda_0(E)\leq v}\int_Ep^A\dd\Lambda_0,&
 V_A(q)&=\inf\{v\geq0:C_A(v)\geq q\}.
\end{align*}

\ifdefined\Needspace\Needspace{12\baselineskip}\fi
\begin{proposition}\label{prop:mass_profiles}
Under Assumptions~\ref{ass:penalty} and~\ref{ass:probgeom}, let $(\pi_\eps)$ be a feasible family satisfying \eqref{eq:near_optimal}. The following hold along any subsequence $\eps_n\downarrow0$ with $A_{N_{\eps_n}}\to A$ in $d_{\mathcal S}$.

\textup{(i)} The convergence $L_\ell\to L_A$ is locally uniform on $[0,\infty)$.

\textup{(ii)} For $t_\eps\to t>0$ put $V_\eps^+=N\mathsf V_\eps(Nt_\eps)$ and $M_\eps^+=\pi_\eps\{r_\eps>Nt_\eps\}$. Then
\begin{align}
 J_A(t)&\leq\liminf V_\eps^+\leq\limsup V_\eps^+\leq J_A(t-),\label{eq:positive_threshold_bounds}\\
 \mathcal M_A(t)&\leq\liminf M_\eps^+\leq\limsup M_\eps^+\leq\mathcal M_A(t-).\label{eq:positive_mass_bounds}
\end{align}
At each common continuity point $t>0$ the limits are
\begin{equation}\label{eq:positive_threshold_profiles}
 V_\eps^+\longrightarrow J_A(t),\qquad M_\eps^+\longrightarrow\mathcal M_A(t).
\end{equation}

\textup{(iii)} Locally uniformly in $\eta\in(0,1)$ we have
\begin{equation}\label{eq:effective_limit}
 Nv_\eta(\eps)\longrightarrow V_A(1-\eta).
\end{equation}
The limit is zero for $1-\eta\leq s_A$ and otherwise is the unique $v>0$ with $C_A(v)=1-\eta$.
\end{proposition}
\begin{proof}
\textup{(i)} Accounting for the atom in the unit mass of $\Gamma_A$, we have
\[
 L_\ell(t)=1-\int\min(k_\ell,t\rho_{1,\ell})\dd(\mu\otimes\Leb),\quad
 L_A(t)=1-\int\min(k_A,t\rho(x))\dd(\mu\otimes\Leb).
\]
For $0\leq t\leq B$, the absolute difference of the integrands on $r<|z|<L$ is bounded by $|k_\ell-k_A|+B|\rho_{1,\ell}-\rho(x)|$. This bound tends to zero in $L^1$ by Theorem~\ref{thm:microscopic_limits}(i) and \eqref{eq:weight}. The inner ball contributes at most $CB r^d$, and tightness controls both tails uniformly in $t$.

\textup{(ii)} The convex functions $L_\ell,L_A$ have right derivatives $-\Lambda_\ell\{p_\ell>t\}$ and $-J_A(t)$ for $t>0$, with $L'_{A,-}(t)=-J_A(t-)$. The derivative $L'_{\ell,+}(t_\eps)$ lies between the secant slopes on $[t-\delta,t_\eps]$ and $[t_\eps,t+\delta]$ for fixed $0<\delta<t$ and small $\eps$. Applying (i) and then letting $\delta\downarrow0$ proves \eqref{eq:positive_threshold_bounds}. Combining $M_\eps^+=L_\ell(t_\eps)+t_\eps V_\eps^+$ with the bound $V_\eps^+\leq1/t_\eps$ and the identity $L_A(t)+tJ_A(t)=\mathcal M_A(t)$ proves \eqref{eq:positive_mass_bounds}.

\textup{(iii)} For $v>0$, set $C_\ell(v)=\sup_{\Lambda_\ell(E)\leq v}\int_Ep_\ell\dd\Lambda_\ell$. The bathtub principle \cite[Sec.~1.14]{LL} for the nonatomic reference measure expresses this optimum as
\begin{equation}\label{eq:bathtub}
 C_\ell(v)=\inf_{t\geq0}[tv+L_\ell(t)],\qquad
 Nv_{1-q}(\eps)=\inf\{v>0:C_\ell(v)\geq q\},\quad 0<q<1.
\end{equation}
The same formula represents $C_A(v)$ with $L_A$ replacing $L_\ell$. Since $L_\ell(0)=L_A(0)=1$, both infima reduce to $[0,1/v]$. Part (i) implies $C_\ell(v)\to C_A(v)$ for $v>0$.

The infimum formula makes $C_A$ nondecreasing and concave on $(0,\infty)$. Absolute continuity of the integral of $p^A\in L^1(\Lambda_0)$ implies $C_A(0+)=s_A=C_A(0)$. The bound $\Lambda_0\{p^A>0\}\leq 2^{d/2}\omega_d C_0(h_{\max})^{d/2}$ in Lemma~\ref{lem:relaxedrow}(i) ensures that $C_A$ reaches one at finite volume. By concavity, the curve increases strictly until it first reaches one.

For $s_A<q<1$, choose positive volumes on either side of $V_A(q)$. Their limiting masses strictly bracket $q$, so the volumes eventually bracket the inverse at finite scale. If $q\leq s_A$, every positive volume has limiting mass greater than $q$, forcing the inverse to zero. The limiting inverse is continuous on $(0,1)$, including at $q=s_A$ when $0<s_A<1$. Monotonicity in $q$ makes convergence locally uniform.
\end{proof}

As $R\to\infty$, both $\mathcal M_A(R)$ and $\mathcal M_A(R-)$ tend to $s_A$ by integrability of $p^A$. Along any subsequence with $A_{N_{\eps_n}}\to A$, the bounds in \eqref{eq:positive_mass_bounds} identify the mass at zero as
\[
 s_A=\lim_{R\to\infty}\liminf_{n\to\infty}\pi_{\eps_n}\{r_{\eps_n}>RN_{\eps_n}\}
     =\lim_{R\to\infty}\limsup_{n\to\infty}\pi_{\eps_n}\{r_{\eps_n}>RN_{\eps_n}\}.
\]

For $t>0$ the profiles $(J_A(t),\mathcal M_A(t))$ reduce to $(0,1)$ under slow variation and to $(\one_{\{t<1\}},\one_{\{t<1\}})$ under rapid variation. Write $J_\beta,\mathcal M_\beta$ for the profiles when $A(p)=p^\beta$ with $\beta>0$.

\begin{corollary}\label{cor:effective_volume_classes}
Under the hypotheses of Theorem~\ref{thm:uniqueness}, let $P$ be regularly or rapidly varying and set $q=1-\eta$. Locally uniformly in $\eta\in(0,1)$ the limit is
\begin{equation}\label{eq:effective_volume_constants}
 Nv_\eta(\eps)\longrightarrow
 \begin{cases}
 0,&P\in\RV_0,\\[2pt]
 J_\beta(t_\eta),&P\in\RV_\beta,\quad\beta>0,\\[2pt]
 q,&P\text{ rapidly varying},
 \end{cases}
\end{equation}
where for regular variation of positive index the threshold $t_\eta>0$ uniquely solves $\mathcal M_\beta(t_\eta)=q$.
\end{corollary}
\begin{proof}
By Proposition~\ref{prop:mass_profiles}(iii) and \eqref{eq:activation_trichotomy}, the point mass and the indicator of a set of unit $\Lambda_0$-measure give $V_A(q)=0$ and $V_A(q)=q$, respectively. For $\beta>0$ all positive levels are null, so \eqref{eq:positive_threshold_profiles} holds at every $t>0$. If $0<t_1<t_2<\operatorname*{ess\,sup}p^A$, then $\mu\{h_\beta>t_2^\beta\}>0$ and the shell $\{t_1<p^A<t_2\}$ has positive mass. It follows that $\mathcal M_\beta$ decreases continuously from one to zero. The bathtub principle now gives $V_A(q)=J_\beta(t_\eta)$.
\end{proof}

\subsection{Nondegeneracy of the mass scale}\label{sec:nondegeneracy}
Under Assumption~\ref{ass:probgeom}, concentration below the volume scale of Theorem~\ref{thm:effective_volume}(ii) is reflected in the mass at zero displacement. For a plan of finite energy define the volume ratio $S_\eta(\eps)=\mathsf V_\eps(0)/v_\eta(\eps)$.

In (a), conditions (i) and (ii) describe the growth of $P$. Condition (iii) excludes the constant slope limit and (iv) excludes mass at zero displacement in every limit. For the given family, (v)--(vii) concern the normalized excess cost, rescaled effective volume and tails of the normalized densities, respectively.
\ifdefined\Needspace\Needspace{7\baselineskip}\fi
\begin{theorem}\label{thm:nondegenerate}
Let Assumptions~\ref{ass:penalty} and~\ref{ass:probgeom} hold. In (a), (c) and (d) fix a feasible family $(\pi_\eps)$ satisfying \eqref{eq:near_optimal}.

\textup{(a)} The following conditions are equivalent.
\begin{enumerate}[label=\textup{(\roman*)}]
\item There exist an exponent $\beta_->0$ and constants $C\geq1$ and $t_0>0$ such that
\begin{equation}\label{eq:lowerpower}
 P(ct)\geq C^{-1}c^{\beta_-}P(t)\qquad(t\geq t_0,\ c\geq1).
\end{equation}
\item The inequality $\liminf_{t\to\infty}P(c_*t)/P(t)>1$ holds for some $c_*>1$.
\item The constant slope $A\equiv1$ does not belong to $\mathcal A(P)$.
\item The mass at zero displacement satisfies $s_A=0$ for every $A\in\mathcal A(P)$.
\item The normalized excess cost obeys $\overline K_\eps\asymp1$.
\item The effective volume satisfies $Nv_\eta(\eps)\asymp_\eta1$ for some \textup{(equivalently, every)} fixed $\eta\in(0,1)$.
\item The normalized densities are asymptotically uniformly integrable, in the sense that
\[
 \lim_{R\to\infty}\limsup_{\eps\downarrow0}
 \int_{\{p_\eps>R\}}p_\eps\dd\Lambda_{\ell_\eps}^{\mathrm{pair}}=0.
\]
\end{enumerate}
\textup{(b)} Suppose a feasible plan satisfies $\mathcal E_N(p_\eps)\leq M_0$ with $M_0>0$. For every $\eta\in(0,1)$ we have
\begin{equation}\label{eq:energy_upper_bounds}
 \overline K_\eps\leq M_0,\qquad Nv_\eta(\eps)\leq C_Q(M_0/\eta)^{d/2}.
\end{equation}
If also \eqref{eq:lowerpower} holds and $N\geq t_0$, let $s=1+\beta_-$ and set $M_s=1+CsM_0$ and $\gamma=d\beta_-/(2s)$. Then
\begin{align}
 \int p_\eps^{s}\dd\Lambda_{\ell_\eps}^{\mathrm{pair}}&\leq M_s,\label{eq:nondegenerate_lp}\\
 Nv_\eta(\eps)&\geq M_s^{-1/\beta_-}(1-\eta)^{s/\beta_-},\label{eq:nondegenerate_volume_quant}\\
 \overline K_\eps&\geq\frac{\gamma}{1+\gamma}
 \left(\frac{M_s^{-1/\beta_-}}{C_Q}\right)^{2/d}.\label{eq:nondegenerate_cost_quant}
\end{align}
For every $R>0$ the density tail satisfies
\[
 \pi_\eps\{r_\eps>RN\}\leq M_sR^{-\beta_-}.
\]
The bound \eqref{eq:lowerpower} also implies $a_A=0$ and $b_A=\infty$ for every $A\in\mathcal A(P)$.

\textup{(c)} If (a)(i) fails, then $\max_{A\in\mathcal A(P)}s_A=1$. Along the common sequence $\eps_n\downarrow0$ from the proof of Theorem~\ref{thm:effective_volume}(iii) we have
\[
 \Gamma_{\eps_n}\rightharpoonup\mu\otimes\delta_0,\qquad
 \overline K_{\eps_n}\to0,\qquad N_{\eps_n}v_\eta(\eps_n)\to0\quad(\text{every fixed }\eta\in(0,1)).
\]

Along this sequence we also have $\pi_{\eps_n}\{r_{\eps_n}>RN_{\eps_n}\}\to1$ for every fixed $R>0$.

\textup{(d)} Suppose that $(\pi_\eps)$ consists of exact minimizers. Then (a) is also equivalent to $\limsup_{\eps\downarrow0}S_\eta(\eps)<\infty$ for some (equivalently, every) fixed $\eta\in(0,1)$. If (a)(i) fails, the ratio satisfies $S_\eta(\eps_n)\to\infty$ along the subsequence in (c) for every fixed $\eta\in(0,1)$.
\end{theorem}
\begin{proof}
The iteration in the proof of Theorem~\ref{thm:effective_volume}(iii) proves (a)(ii)$\Rightarrow$(a)(i). For the converse, choose $c_*$ such that $C^{-1}c_*^{\beta_-}>1$.

Under (a)(i), apply \eqref{eq:lowerpower} at $(t,c)=(Np,1/p)$ for $0<p<1$ and at $(N,p)$ for $p>1$. Pass to a slope limit at continuity points and use right-continuity to obtain
\[
 A(p)\leq Cp^{\beta_-}\quad(0<p<1),\qquad
 A(p)\geq C^{-1}p^{\beta_-}\quad(p>1).
\]
These bounds imply $a_A=0$ and $b_A=\infty$, as asserted in (b), and exclude the constant slope $A\equiv1$. Since $b_A=\infty$, the saturation capacity is infinite. Lemma~\ref{lem:relaxedrow}(i) implies $s_A=0$ for every $A\in\mathcal A(P)$. This proves (a)(iii) and (iv).

For (b), integrate \eqref{eq:gap_section_bound} in $x$ and use continuity from above. Since $N\ell^d=1$ we have
\[
 N\lambda\{Q_\ell\leq u\}\leq C_Qu^{d/2}\qquad(u>0),
\]
and $\overline K_\eps\leq\mathcal E_N(p_\eps)\leq M_0$ since $g_N\geq0$. Markov's inequality puts at least $1-\eta$ of the mass in $\{Q_\ell\leq M_0/\eta\}$, proving \eqref{eq:energy_upper_bounds}.

Assume \eqref{eq:lowerpower} and $N\geq t_0$. For $p\geq1$, integration of $A_N(p)\geq C^{-1}p^{\beta_-}$ from one gives $g_N(p)\geq(p^s-1)/(Cs)$. Since $p^s\leq p$ on $[0,1]$, we have $p^s\leq p+Cs g_N(p)$ for all $p\geq0$. Integrating and using \eqref{eq:normalized_objective} and unit mass proves \eqref{eq:nondegenerate_lp}. The tail estimate follows on $\{p_\eps>R\}$ from $p_\eps\leq R^{-\beta_-}p_\eps^s$.

For any measurable $E\subset X\times Y$, H\"older's inequality implies
\begin{equation}\label{eq:nondegenerate_mass_bound}
 \pi_\eps(E)\leq M_s^{1/s}[N\lambda(E)]^{\beta_-/s}.
\end{equation}
For sets of mass at least $1-\eta$ this proves \eqref{eq:nondegenerate_volume_quant}. Taking $E=\{Q_\ell\leq u\}$ instead gives $\pi_\eps(E)\leq Du^\gamma$ with $D=M_s^{1/s}C_Q^{\beta_-/s}$. Integrating the complementary tail, we find
\[
 \overline K_\eps=\int_0^\infty\pi_\eps\{Q_\ell>u\}\dd u
 \geq\int_0^{D^{-1/\gamma}}(1-Du^\gamma)\dd u
 =\frac{\gamma}{1+\gamma}D^{-1/\gamma}.
\]
With $D^{-1/\gamma}=(M_s^{-1/\beta_-}/C_Q)^{2/d}$, this is \eqref{eq:nondegenerate_cost_quant}.

For the given near-optimal family, the cell comparison in the proof of Theorem~\ref{thm:microscopic_limits} bounds $\mathcal E_N(p_\eps)$ uniformly for small $\eps$. Under (a)(i), part (b) now implies (a)(v)--(vii).

If (a)(i) fails, Theorem~\ref{thm:effective_volume}(iii) supplies a common sequence with $N_n=N_{\eps_n}$ and $A_{N_n}\to1$ locally uniformly on $(0,\infty)$. For $A\equiv1$ the limiting law satisfies $s_A=1$ and $\overline K_A=0$, while $\mathcal M_A(R)=1$ for all $R>0$. Theorem~\ref{thm:microscopic_limits} and Proposition~\ref{prop:mass_profiles}(ii)--(iii) prove (c). This single sequence rules out (a)(iii)--(vii) simultaneously.

For exact minimizers, divide $N\mathsf V_\eps(0)\asymp1$ in \eqref{eq:universal_support} by $Nv_\eta(\eps)$. Then (a)(vi) and (c) imply (d).
\end{proof}

\begin{corollary}\label{cor:sharp_tv}
Under Assumptions~\ref{ass:penalty} and~\ref{ass:probgeom}, fix the marginals and penalty. Consider feasible families satisfying \eqref{eq:near_optimal}.

\textup{(i)} Let $\eps_n\downarrow0$ with $A_{N_{\eps_n}}\to A$ in $d_{\mathcal S}$. For any two families the laws $\Gamma_\eps,\widetilde\Gamma_\eps$ satisfy
\[
 \limsup_{n\to\infty}d_{\mathrm{TV}}(\Gamma_{\eps_n},\widetilde\Gamma_{\eps_n})\leq s_A.
\]
For each prescribed first family, there exists a second family for which the distance converges to $s_A$ along this subsequence.

\textup{(ii)} Each of the following is equivalent to Theorem~\ref{thm:nondegenerate}(a)(i).
\begin{enumerate}[label=\textup{(\alph*)}]
\item For every pair of families we have $d_{\mathrm{TV}}(\Gamma_\eps,\widetilde\Gamma_\eps)\to0$ as $\eps\downarrow0$.
\item Every family satisfies $d_{\mathrm{TV}}(\Gamma_\eps,\widehat\Gamma_{N_\eps})\to0$ as $\eps\downarrow0$.
\end{enumerate}
\end{corollary}
\begin{proof}
\textup{(i)} Theorem~\ref{thm:microscopic_limits}(iii) implies $\int(k_A-k_\ell)_+\dd(\mu\otimes\Leb)\to0$ and the analogous limit for $\widetilde k_\ell$. Integrating $\min(k_\ell,\widetilde k_\ell)\geq k_A-(k_A-k_\ell)_+-(k_A-\widetilde k_\ell)_+$ bounds the liminf of the overlap mass below by $1-s_A$. The distance is one minus this overlap.

If $s_A=0$, every pair attains the bound. Otherwise \eqref{eq:rowrelax} forces $b_A<\infty$, so $c_A=\infty$. Fix the first family. After discarding repetitions, we may assume that $\eps_n$ decreases strictly. Write $\ell_n=\ell_{\eps_n}$ and $N_n=N_{\eps_n}$.

For each $j\geq1$, follow Step~2 in the proof of Theorem~\ref{thm:microscopic_limits}. Choose $J$ large, then $K$ large and $\delta$ small, restoring the mass $m_A(x)+e_K(x)$ on $G_J$. The resulting even source profile $p^{(j)}$ is bounded, has bounded displacement support and unit conditional mass, and has energy at most $\overline E_A+1/j$ for $\psi=g_A$.

Fix $C_j>\max\{1,\|p^{(j)}\|_\infty\}$. Restricting $g_A$ to $[0,C_j]$ preserves this energy. Since $g_{N_n}\to g_A$ locally uniformly on $[0,\infty)$, Lemma~\ref{lem:recovery} with $\psi_{\ell_n}=g_{N_n}$ and $c_{\max}=C_j$ produces couplings $\pi_{n,j}=r_{n,j}\lambda$ with both prescribed marginals and $r_{n,j}\leq C_jN_n$ for large $n$. Combining \eqref{eq:recenergy} and \eqref{eq:microscopic_value} gives $\limsup_n\delta_{\eps_n}(\pi_{n,j})\leq1/j$.

For fixed $j$ and all large $n$ we obtain
\[
 \begin{aligned}
 d_{\mathrm{TV}}(\pi_{\eps_n},\pi_{n,j})
 &=\int(r_{\eps_n}-r_{n,j})_+\dd\lambda\\
 &\geq\int(r_{\eps_n}-C_jN_n)_+\dd\lambda=L_{\ell_n}(C_j).
 \end{aligned}
\]
Proposition~\ref{prop:mass_profiles}(i) implies $L_{\ell_n}(C_j)\to L_A(C_j)\geq s_A$ as $n\to\infty$.

Choose $n_1<n_2<\cdots$ so that $\delta_{\eps_n}(\pi_{n,j})\leq2/j$ and $d_{\mathrm{TV}}(\pi_{\eps_n},\pi_{n,j})\geq s_A-1/j$ for all $n\geq n_j$. Set $\widetilde\pi_{\eps_n}=\pi_{n,j}$ on $n_j\leq n<n_{j+1}$ and use exact minimizers elsewhere. Since the block index tends to infinity, the second family satisfies \eqref{eq:near_optimal}. The invertible map $\mathcal Z_{\ell_n}$ preserves total variation, so the bounds imply convergence to $s_A$.

\textup{(ii)} Under \eqref{eq:lowerpower}, Theorem~\ref{thm:nondegenerate}(a)(iv) and Proposition~\ref{prop:local_approximation} imply (b). Since both families are compared with the same reference law at each scale, (b) implies (a) by the triangle inequality. If \eqref{eq:lowerpower} fails, the subsequence in Theorem~\ref{thm:nondegenerate}(c) has $A\equiv1$ and $s_A=1$. Taking the exact minimizers as the first family in (i) contradicts (a).
\end{proof}

The oscillatory example in the introduction extends to $P(t)=t^\beta e^{\delta\sin\log t}$ for $t\geq1$ and $P(t)=t$ below one, with $\beta>\delta>0$. The function $P$ is strictly increasing and satisfies \eqref{eq:lowerpower}, so Theorem~\ref{thm:nondegenerate} and \eqref{eq:local_profile_tv} apply. Along $N_j\to\infty$ with $\log N_j\bmod 2\pi\to\theta$, the limiting slope is $A_\theta^{\mathrm{osc}}(p)=p^\beta e^{\delta[\sin(\theta+\log p)-\sin\theta]}$. If two phases induce the same joint law, the argument leading to \eqref{eq:inverse_response} applies to this pair alone. Since both initial slopes vanish, the two slopes agree near zero. The coefficients of $\sin(\log p)$ and $\cos(\log p)-1$ in the logarithm then determine $\theta$ modulo $2\pi$. For uniform marginals on $[0,1]$, we have $H=\rho=1$ a.e., so the law in \eqref{eq:ext_profile} is independent of $x$. The joint limits are products with $\mu$, and distinct phases therefore have distinct displacement limits.

\subsection{Realizability and identification}\label{sec:realizability}
\begin{proposition}\label{prop:ext_realization}
There exists a nonnegative, strictly convex and superlinear function $f\in C^1([0,\infty))$, with $f(0)=f'(0+)=0$, such that $\mathcal A(f')=\mathcal S$.
\end{proposition}

\begin{proof}
For $A\in\mathcal S$ the function $B(v)=\log A(e^v)$ is nondecreasing, nonpositive for $v<0$ and nonnegative for $v>0$. Given an integer $m\geq1$, clip $B$ to $[-m,m]$ and interpolate linearly on the mesh of step $1/m$ in $[-m,m]$, prescribing zero at the origin. The sign conditions preserve monotonicity. Extend affinely with positive slope outside the interval and add $v/m$. The resulting continuous strictly increasing $b_m$ converges to $B$ at each continuity point $v\ne0$, including infinite values.

Set $\widetilde A_m(p)=\exp(b_m(\log p))$. At $p=1$ this equals one, as does $A(1)$ if $A$ is continuous there. Lemma~\ref{lem:extended_slopes} now implies $d_{\mathcal S}(\widetilde A_m,A)\to0$. By compactness, choose a countable dense set of approximants. Repeating successively longer initial segments of an enumeration produces $b_j$ such that every tail of $\widetilde A^{(j)}(p)=\exp(b_j(\log p))$ is dense.

On disjoint ordered intervals $[U_j-j,U_j+j]\subset(0,\infty)$ separated by positive gaps, set $B_*(U_j+v)=c_j+b_j(v)$ for $|v|\leq j$. Choose $c_j$ so that the first interval starts above zero and the increase across each subsequent gap is at least one. Interpolate affinely across the gaps starting at $B_*(0)=0$. Then $P(t)=\exp(B_*(\log t))$ for $t\geq1$, extended by $P(t)=t$ below one, is continuous, strictly increasing and unbounded. Its integral $f(t)=\int_0^tP(s)\dd s$ has the stated properties.

At $N_j=e^{U_j}$ we have $\log A_{N_j}(e^v)=b_j(v)$ on $[-j,j]$, so
\[
 d_{\mathcal S}(A_{N_j},\widetilde A^{(j)})\leq\sum_{k>j}2^{-k}=2^{-j}.
\]
Every tail is dense, so we can choose $j_n\uparrow\infty$ with $A_{N_{j_n}}\to A$ for any $A\in\mathcal S$. Lemma~\ref{lem:extended_slopes} proves the reverse inclusion.
\end{proof}

For $\alpha>0$, consider $A_\alpha(p)=b_\alpha[1-(1+p)^{-\alpha}]$ with $b_\alpha=(1-2^{-\alpha})^{-1}$. Proposition~\ref{prop:ext_realization} realizes this slope. Direct integration in \eqref{eq:saturation_capacity} gives
\begin{equation}\label{eq:capacity_dimension_threshold}
 \operatorname{Cap}_d(A_\alpha)=\frac{2^{d/2}\omega_d b_\alpha^{d/2}}{\alpha d/2-1}\quad(\alpha>2/d),\qquad
 \operatorname{Cap}_d(A_\alpha)=\infty\quad(\alpha\leq2/d).
\end{equation}
By \eqref{eq:saturation_mass}, the conditional mass at zero is $[1-\sigma(x)\operatorname{Cap}_d(A_\alpha)]_+$ for $\mu$-a.e. $x$. For uniform marginals on the same cube of volume $V$, it is $[1-\operatorname{Cap}_d(A_\alpha)/V]_+$, positive exactly when $V>\operatorname{Cap}_d(A_\alpha)$.

The law $\Gamma_A$ determines $\tau_A$ a.e. and $\overline K_A$. Integrating Lemma~\ref{lem:relaxedrow}(iii) gives
\begin{equation}\label{eq:height_observability}
 a_A=\overline E_A+\tfrac2d\overline K_A-\int_X\tau_A\dd\mu.
\end{equation}
Thus $\overline E_A$ and $\Gamma_A$ together determine $h_A=a_A+\tau_A$ a.e. The law alone need not determine the height. For uniform marginals on $[0,1]$, Proposition~\ref{prop:ext_realization} realizes the two slopes $A_{\mathrm I}(p)=p$ and $A_{\mathrm{II}}(p)=p+\min\{1/8,{(1-p)_+}/2\}$ for the same penalty. Since $h_*=(3/(4\sqrt2))^{2/3}<3/4$, the respective heights $h_*$ and $h_*+1/8$ produce the same profile $(h_*-z^2/2)_+$. By \eqref{eq:height_observability}, the second limiting energy exceeds the first by $1/8$.

\subsection{Stability for power penalties}\label{sec:power_stability}
Bayraktar, Eckstein, and Zhang \cite{BEZ} study Wasserstein stability under changes of marginals. With marginals fixed, the weaker hypotheses of Section~\ref{sec:main} suffice. The bound \eqref{eq:universal_support} controls the volume of the deficit set $\{r_\eps<r_\eps^*\}$.

\begin{proposition}\label{prop:power_stability}
Let $\mu,\nu$ have bounded densities and compact supports, and suppose that up to an affine term the penalty is $f(r)=r^m/m$ with $m>1$. Let $\pi_\eps^*=r_\eps^*\lambda$ be the minimizer and fix $C_S$ with $N\lambda\{r_\eps^*>0\}\leq C_S$ for all sufficiently small $\eps$. Let $\pi_\eps$ be any feasible plan of finite objective value and write $\delta_\eps$ for its normalized error as in Section~\ref{sec:effective_volume}. For all such $\eps$ the total variation distance satisfies
\begin{equation}\label{eq:power_tv_stability}
 d_{\mathrm{TV}}(\pi_\eps,\pi_\eps^*)\leq
 \begin{cases}
  \displaystyle\sqrt{\frac{2}{m-1}}\,C_S^{(m-1)/2}\delta_\eps^{1/2},&1<m\leq2,\\[4pt]
  \displaystyle\left(\frac{m}{m-1}\right)^{1/m}C_S^{1-1/m}\delta_\eps^{1/m},&m\geq2.
 \end{cases}
\end{equation}
The same estimate holds for the corresponding microscopic laws whenever they are defined.
\end{proposition}
\begin{proof}
Set $p=r_\eps/N$ and $q=r_\eps^*/N$. Write $\Lambda=N\lambda$ and $g(t)=t^m/m$. Since $\ell^2=\eps N^{m-1}$, the residual in \eqref{eq:volume_residual} satisfies $D(r_\eps)/N=g(p)-g(q)-b_\eps(p-q)$ with $b_\eps=g'(q)$ on $\{q>0\}$ and $b_\eps\leq0$ elsewhere. Integration gives
\begin{equation}\label{eq:power_bregman_gap}
 \delta_\eps\geq\int D_g(p,q)\dd\Lambda,
 \qquad D_g(p,q)=g(p)-g(q)-g'(q)(p-q).
\end{equation}
Both plans have unit mass, so $d_{\mathrm{TV}}(\pi_\eps,\pi_\eps^*)=\int_{\{p<q\}}(q-p)\dd\Lambda$. On this set $D_g(p,q)=(m-1)\int_p^q(t-p)t^{m-2}\dd t$.

For $m\geq2$ the remainder is at least $(m-1)(q-p)^m/m$. The corresponding estimate follows from H\"older's inequality on $\{q>0\}$ and the bound $\Lambda\{q>0\}\leq C_S$. For $1<m\leq2$ the remainder is at least $(m-1)q^{m-2}(q-p)^2/2$. Apply weighted Cauchy--Schwarz, using $\int_{\{q>0\}}q^{2-m}\dd\Lambda\leq C_S^{m-1}$ by Jensen's inequality and $\int q\dd\Lambda=1$.

For a Borel version of $T$, the map $(x,y)\mapsto(x,(y-T(x))/\ell)$ has measurable inverse $(x,z)\mapsto(x,T(x)+\ell z)$ and preserves total variation.
\end{proof}

\subsection{Instability under near-optimality}\label{sec:instability}

Under the marginal assumptions of Proposition~\ref{prop:power_stability}, concavity of the mass curve implies $v_\eta(\eps)\leq(1-\eta)\mathsf V_\eps(0)$. Equality requires the density to be constant a.e. on its positivity set. Lemma~\ref{lem:dual}(ii) excludes positive levels of positive volume for exact minimizers, so $S_\eta(\eps)>1/(1-\eta)$.
Near-optimal plans can attain the lower bound $1/(1-\eta)$. Take uniform marginals on $[0,1]$ and $f(t)=(1+t)\log(1+t)-t$. Partition $[0,1]$ into $J=\lceil N\log N\rceil$ equal intervals $I_i$. The coupling $\pi_\eps$ with density $J\sum_i\one_{I_i\times I_i}$ satisfies
\[
 \ell_\eps^{-2}\mathcal F_{f,\eps}(\pi_\eps)=N^2/(12J^2)+f(J)/(JP(N))\to1.
\]
By \eqref{eq:activation_energy_constants} the normalized minimum has the same limit, proving \eqref{eq:near_optimal}. Here $\mathsf V_\eps(0)=1/J=o(N^{-1})$ and $v_\eta(\eps)=(1-\eta)/J$, so $S_\eta(\eps)=1/(1-\eta)$ despite the failure of the growth criterion.

Refine each interval into $k=\lceil\log N\rceil$ equal pieces. Near-optimality persists since $\log(kJ)\sim\log N$ and $N/(kJ)\to0$. The positivity sets intersect in volume $1/(kJ)$. Integrating the smaller density there gives overlap mass $1/k$. The microscopic laws have total variation distance $1-1/k\to1$ despite their common weak limit $\mu\otimes\delta_0$.

\ifdefined\Needspace\Needspace{10\baselineskip}\fi
\section{Conclusions}\label{sec:conclusions}
For compactly supported marginals with bounded densities, the effective volume of a near-optimal family is comparable to the minimizer's support volume precisely when the shifted derivative $P$ has a positive lower Matuszewska index. If the supports are also convex and the densities bounded away from zero, this criterion is equivalent to the absence of mass at zero displacement in every subsequential microscopic limit. Along any subsequence with convergent normalized slopes, the limiting mass at zero bounds the limsup of the total variation distance between the microscopic laws of two near-optimal families at the same weight. For fixed marginals and penalty, a second family attains this bound for any prescribed first family. Weak convergence of the full family is equivalent to regular or rapid variation of $P$, a condition independent of the volume criterion.

Under slow variation the rescaled displacement converges in law to zero. In the preceding example, the two near-optimal families have this same limit even though the ratio of their block widths tends to infinity. Can a finer rescaling reveal a nondegenerate displacement law for exact minimizers? If so, what accuracy in the objective value would suffice for approximate plans to recover that law?

\ifdefined\Needspace\Needspace{7\baselineskip}\fi
\appendix
\section{Classical transport geometry}\label{app:classical_geometry}
\begin{proof}[Proof of Lemma~\ref{lem:classical_geometry}]
\textup{(i)} In dimension one, the quantile representation $T=F_\nu^{-1}\circ F_\mu$ on the closed support intervals and the density bounds imply
\[
 \frac{c_0}{C_0}|x-x'|\leq |T(x)-T(x')|\leq\frac{C_0}{c_0}|x-x'|,
 \qquad T'(x)=\frac{\rho_0(x)}{\rho_1(T(x))}\quad\text{a.e.}
\]
Here $F_\mu,F_\nu$ are the distribution functions. We may differentiate $F_\nu\circ T=F_\mu$ a.e. because $T^{-1}$ preserves null sets. Strict increase of $T$ and $S$ makes both potentials strictly convex on the closed intervals.

For $d\geq2$, take a convex test set $E$ with barycenter $z\in X$ and put $E_{1/2}=z+(E-z)/2$. Since $z+((E\cap X)-z)/2\subset E_{1/2}\cap X$, the density bounds imply $\mu(E)\leq2^d(C_0/c_0)\mu(E_{1/2})$. The analogous estimate for $\nu$ verifies doubling \cite[Definition~2.2]{JS}. By \cite[Corollary~3.4 and Theorem~1.1]{JS} applied in both directions, we obtain strict convexity on the closed supports and continuous extension of the interior gradients to the boundary (see also \cite{CaffarelliBoundary,CaffarelliMaps}).

In every dimension, restricted conjugacy and strict convexity make each contact fiber a singleton. Extend the potentials to $\R^d$ by the same suprema over $Y$ and $X$. On the supports, each subdifferential is the convex hull of the corresponding contact fiber, so both extensions are differentiable there. The projections of the compact relation $\mathcal C$ are continuous bijections, hence homeomorphisms. The inverse maps agree with $T,S$ in the interiors. Invariance of domain gives $T(X^\circ)=Y^\circ$.

For every Borel $E\subset X$, the pushforward identities imply
\[
 |T(E)|=\int_E\frac{\rho_0(x)}{\rho_1(T(x))}\,\dd x.
\]
This identity and its analogue for $S$ prove \eqref{eq:transport_volume_distortion}. The interior Alexandrov density and the a.e. Hessian determinant both equal $\rho_0/(\rho_1\circ T)$ by the subgradient image formula. Applying it also to $S$ proves positive definiteness a.e. Both potentials belong to $W^{2,1}_{\mathrm{loc}}$ by the quantile formula for $d=1$ and \cite[Corollary~1.2]{DPF} for $d\geq2$.

Integration along coordinate lines bounds the trace by
\[
 \int_{X^\circ}\operatorname{tr}H\dd x
 \leq\sum_{i=1}^d(\sup_{y\in Y}y_i-\inf_{y\in Y}y_i)\,
 \mathcal L^{d-1}(\operatorname{pr}_{e_i^\perp}X).
\]
For $d=1$ the measure $\mathcal L^0$ counts points. The bound $\|H\|\leq\operatorname{tr}H$ and boundedness of $T$ imply $T\in W^{1,1}(X^\circ)$. The same argument applies to $S$.

At an interior Alexandrov point $x$, the convex functions
\[
 u_r(w)=\frac{\varphi(x+rw)-\varphi(x)-rT(x)\cdot w}{r^2}
\]
converge locally uniformly to $u(w)=w^\top H(x)w/2$. Supporting inequalities at $w\in B_1$ with increments $\pm se$ for $|e|=1$ and $0<s<1$ imply
\[
 |\nabla u_r(w)-H(x)w|\leq 2s^{-1}\|u_r-u\|_{L^\infty(B_2)}+s\|H(x)\|/2.
\]
Let $r\downarrow0$ and then $s\downarrow0$. Uniform convergence of the rescaled gradients on $B_1$ proves differentiability of $T$ at $x$. The same argument applies to $S$ at its Alexandrov points. By \eqref{eq:transport_volume_distortion} the exceptional set for $S$ has null preimage under $T$. Differentiating $S\circ T=\id$ now gives $DS(T(x))=H(x)^{-1}$ a.e.

\textup{(ii)} At such $x$, integration of the affine expansion of $S$ along $[T(x),T(x)+\ell z]$ proves \eqref{eq:localgap} uniformly for bounded $z$. In source coordinates take $z=(T(x+\ell\xi)-T(x))/\ell\to H(x)\xi$.

\textup{(iii)} Suppose $C=\{y\in Y^\circ:Q_0(x,y)<u\}$ has positive volume. Choosing a John ellipsoid $y_c+LB_1$ of its closure gives $y_c+LB_1\subset C$ and $|C|\leq d^d\omega_d|\det L|$. Supporting inequalities at $v\in B_{1/2}$ with increments $\pm e/2$ for $|e|=1$ give $|L^\top\nabla_yQ_0|\leq2u$. Since $\nabla_y Q_0(x,y)=S(y)-x$, the half ellipsoid $E=y_c+LB_{1/2}$ satisfies $S(E)-x\subset L^{-\top}\overline B_{2u}$.

Applying \eqref{eq:transport_volume_distortion} to $S$, we obtain
\[
 \frac{c_0}{C_0}\omega_d2^{-d}|\det L|
 \leq |S(y_c+LB_{1/2})|\leq\frac{\omega_d(2u)^d}{|\det L|}.
\]
Hence $|\det L|\leq2^d\sqrt{C_0/c_0}\,u^{d/2}$. John's estimate and the density bound imply \eqref{eq:gap_section_bound}.

\textup{(iv)} Fix $\ell>0$ and $\xi\ne0$. Since $T\in W^{1,1}(X^\circ)$, its continuous representative is absolutely continuous on compact segments of almost every line parallel to $\xi$. For a.e. $x$ with $x,x+\ell\xi\in X^\circ$, the segment lies in $X^\circ$ by convexity. Along this segment $u(t)=\varphi(x+t\ell\xi)$ has absolutely continuous derivative $u'(t)=\ell\xi\cdot T(x+t\ell\xi)$ with $u''(t)=\ell^2\xi^\top H(x+t\ell\xi)\xi$ a.e. Integration by parts shows that $Q_0(x,T(x+\ell\xi))=u(0)-u(1)+u'(1)=\int_0^1t u''(t)\dd t$. Fubini's theorem then gives
\begin{equation}\label{eq:gap_segment_identity}
 \frac{Q_0(x,T(x+\ell\xi))}{\ell^2}
 =\int_0^1 t\,\xi^\top H(x+t\ell\xi)\xi\dd t
\end{equation}
for a.e. $(x,\xi)$ with both endpoints in the interior. Extend $H$ by zero. On these pairs with $\xi\in B_R$, the $L^1(\mu\otimes\Leb)$ error relative to $\xi^\top H(x)\xi/2$ is bounded by
\[
 C_0\int_{B_R}|\xi|^2\int_0^1 t\,\|H(\cdot+t\ell\xi)-H\|_{L^1(\R^d)}\dd t\dd\xi\longrightarrow0.
\]
On the remaining set $x+\ell\xi\notin X$, the contribution of the limiting quadratic form tends to zero by dominated convergence. This proves \eqref{eq:pullback_gap_l1}.
\end{proof}

\section{Recovery of the marginals}\label{app:recovery}
\begin{proof}[Proof of Lemma~\ref{lem:recovery}]
We construct a symmetric coupling on $X\times X$ with reference measure $\mu\otimes\mu$. Set $\underline\rho=\operatorname*{ess\,inf}_{\Leb|_X}\rho_0>0$ and take $C_*=c_{\max}$ if $c_{\max}<\infty$ and $C_*>\max(1,\|p^{\mathrm{src}}\|_\infty)$ otherwise. Pushing the second coordinate forward by $T$ transforms a density $R$ into a density $R_T$ relative to $\lambda$, with normalized energy
\[
 \mathcal E_\ell(R)=\int[Q_\ell R_T/M+\psi_\ell(R_T/M)]\dd\Lambda_\ell^{\mathrm{pair}},
 \qquad R_T(x,y)=R(x,T^{-1}(y)).
\]

An affine minorant of $\psi$ controls its negative part on the bounded range and support of the profile. Finite energy and $\rho_0\geq\underline\rho$ imply $\psi(p^{\mathrm{src}})\in L^1(\mu\otimes\Leb)$ even when the penalty is infinite at the endpoint. Set the profile to zero on this exceptional null set and its reflection in $\xi$ to preserve evenness.

Extend the profile by zero off $X$ in its first variable and the pair kernels by zero off $X\times X$. Form the symmetric kernel
\[
 \mathcal K_\ell(x,x')=M\min\{p_x^{\mathrm{src}}((x'-x)/\ell),p_{x'}^{\mathrm{src}}((x-x')/\ell)\},\qquad
 m_\ell(x)=\int \mathcal K_\ell(x,x')\mu(\dd x').
\]
For a.e. $\xi$, continuity of translations implies $\|p^{\mathrm{src}}_{\cdot+\ell\xi}(\xi)-p^{\mathrm{src}}_{\cdot}(\xi)\|_{L^1(\R^d)}\to0$ with integrable majorant $2\|p^{\mathrm{src}}_{\cdot}(\xi)\|_{L^1(\R^d)}$ in $\xi$. Evenness of the profile, the density bound and dominated convergence imply $M^{-1}\mathcal K_\ell(x,x+\ell\xi)\to p_x^{\mathrm{src}}(\xi)$ in $L^1(\mu\otimes\Leb)$. Integrating against $\rho_{0,\ell}$ and using \eqref{eq:weight} and unit conditional mass, we obtain $m_\ell\to1$ in $L^1(\mu)$.

For $0<\kappa<1/2$ reserve mass for the correction by setting
\[
 \widetilde{\mathcal K}_\ell(x,x')=\frac{(1-\kappa)\mathcal K_\ell(x,x')}{\max(1,m_\ell(x),m_\ell(x'))}.
\]
For fixed $x$, integrate the loss relative to $(1-\kappa)\mathcal K_\ell$ in $x'$ over $\{m_\ell(x)\geq m_\ell(x')\}$. The loss on this part of the row is at most $(1-\kappa)(m_\ell(x)-1)_+$. By symmetry the total $L^1(\mu\otimes\mu)$ loss is at most $2(1-\kappa)\int_X(m_\ell-1)_+\dd\mu=o(1)$. In source coordinates the retained density weighted by $\rho_{0,\ell}$ therefore converges to $(1-\kappa)p_x^{\mathrm{src}}(\xi)\rho_0(x)$ in $L^1(\mu\otimes\Leb)$.

Each retained row has mass at most $1-\kappa$, with deficit
\begin{equation}\label{eq:deficit}
 a_\ell(x)=1-\int\widetilde{\mathcal K}_\ell(x,x')\,\mu(\dd x')=\kappa+\Delta_\ell(x),
 \qquad 0\leq \Delta_\ell\leq1-\kappa,\quad \int \Delta_\ell\dd\mu\to0.
\end{equation}

We fill these deficits on two scales. Take fine Voronoi cells $D_i$ from \eqref{eq:partition_kernel} at scale $L_0\ell$ and write $q_i=\mu(D_i)$. Choose $L_0$ independently of $\kappa$ so that $q_i^{-1}\leq C_*M/8$ for small $\ell$.
Choose a maximal $L_\kappa\ell$-separated subset of the fine centers. Assign each fine center and its cell to the nearest coarse center. Each coarse cell $C_j$ has diameter $O((L_\kappa+L_0)\ell)$ and contains $X\cap B_{(L_\kappa/2-2L_0)\ell}(x_j^{\mathrm c})$, since any fine cell meeting this ball has its center within $L_\kappa\ell/2$ of $x_j^{\mathrm c}$. By \eqref{eq:ball_mass} choose $L_\kappa>4L_0$ with $q_j^{\mathrm c}=\mu(C_j)\geq16/(\kappa^2 C_* M)$ for small $\ell$.

Put $E_j=\int_{C_j}\Delta_\ell\dd\mu$. If $E_j\leq\kappa q_j^{\mathrm c}/2$, define
\begin{equation}\label{eq:cap_fill_good}
 \mathcal B_\ell(x,x')=\frac{\Delta_\ell(x)+\Delta_\ell(x')}{q_j^{\mathrm c}}
 +\sum_{D_i\subset C_j}\one_{D_i}(x)\one_{D_i}(x')\frac{\kappa-E_j/q_j^{\mathrm c}}{q_i}
 \qquad(x,x'\in C_j).
\end{equation}
Otherwise set $\mathcal B_\ell=a_\ell(x)a_\ell(x')/\int_{C_j}a_\ell\dd\mu$ on $C_j\times C_j$. Between distinct coarse cells put $\mathcal B_\ell=0$. In both cases the correction is symmetric and nonnegative with row integral $a_\ell(x)$, so $(\widetilde{\mathcal K}_\ell+\mathcal B_\ell)(\mu\otimes\mu)$ has both marginals $\mu$.

In the first case the correction satisfies
\[
 \mathcal B_\ell\leq 2/q_j^{\mathrm c}+\kappa/\min_i q_i
 \leq (\kappa^2+\kappa)C_*M/8\leq\kappa C_*M/2.
\]
On the remaining cells $\kappa\leq a_\ell\leq1$ implies $\mathcal B_\ell\leq1/(\kappa q_j^{\mathrm c})\leq\kappa C_*M/16$. Thus
\begin{equation}\label{eq:cap_margin}
 0\leq(\widetilde{\mathcal K}_\ell+\mathcal B_\ell)/M\leq(1-\kappa/2)C_*.
\end{equation}

Compare $\mathcal B_\ell$ with $\mathcal B_\ell^0=\kappa W_{L_0\ell}$. On a cell of the first type the coarse term adds mass $2E_j$ and the fine term removes $E_j$. On a cell of the second type the two kernels have combined mass $2\kappa q_j^{\mathrm c}+E_j<5E_j$. Summing over $j$ gives
\begin{equation}\label{eq:recovery_fill_error}
 \|\mathcal B_\ell-\mathcal B_\ell^0\|_{L^1(\mu\otimes\mu)}\leq5\int \Delta_\ell\dd\mu\to0.
\end{equation}

In source coordinates, with $x'=x+\ell\xi$, set
\[
 u_\ell(x,\xi)=\frac{\widetilde{\mathcal K}_\ell(x,x')}{M},\quad
 v_\ell(x,\xi)=\frac{\mathcal B_\ell(x,x')}{\kappa M},\quad
 v_\ell^0(x,\xi)=\frac{\mathcal B_\ell^0(x,x')}{\kappa M}.
\]
For fixed $\kappa$, put $u=u_\ell+\kappa v_\ell$ and $v=(1-\kappa)p_x^{\mathrm{src}}+\kappa v_\ell^0$. Both vanish outside $\Omega_\kappa=X\times B_{R_\kappa}$ by the support and cell bounds. When $x+\ell\xi\notin X$, retain the profile in $v$ and set $\rho_{0,\ell}=0$. By \eqref{eq:cap_margin} and $v_\ell^0\leq C_*/8$, both functions take values in $[0,(1-\kappa/2)C_*]$. Writing $\|\cdot\|_1$ for the $L^1(\mu\otimes\Leb)$ norm, we obtain
\[
 \begin{aligned}
 \|u-v\|_{L^1(\Lambda_\ell^{\mathrm{src}})}
 &\leq\|u_\ell-(1-\kappa)p_x^{\mathrm{src}}\|_{L^1(\Lambda_\ell^{\mathrm{src}})}
 +\|\mathcal B_\ell-\mathcal B_\ell^0\|_{L^1(\mu\otimes\mu)}\longrightarrow0,
 \end{aligned}
\]
by convergence of the retained kernel and the estimates \eqref{eq:weight} and \eqref{eq:recovery_fill_error}.

For fixed $\kappa$, the functions $w_\ell=|u-v|\rho_{0,\ell}$ are uniformly bounded on $\Omega_\kappa$ and tend to zero in $L^1$ there. The rescaled gaps converge in $L^1$ and are therefore uniformly integrable. It follows that $\int\widehat Q_\ell^{\mathrm{src}}w_\ell\dd\mu\dd\xi\to0$.

\ifdefined\Needspace\Needspace{5\baselineskip}\fi
On the common range $[0,(1-\kappa/2)C_*]\subset[0,c_{\max})$ we have $\psi_\ell\to\psi$ uniformly and $\psi$ is uniformly continuous. Since $\sup_\ell\Lambda_\ell^{\mathrm{src}}(\Omega_\kappa)<\infty$, the weighted $L^1$ estimate and $\psi_\ell(0)=\psi(0)=0$ imply $\int|\psi_\ell(u)-\psi(v)|\dd\Lambda_\ell^{\mathrm{src}}\to0$. Convexity implies
\[
 \psi(v)\leq(1-\kappa)\psi(p_x^{\mathrm{src}})+\kappa\psi(v_\ell^0).
\]
The reference correction $v_\ell^0\leq C_*/8$ vanishes outside $B_{2L_0}$ independently of $\kappa$. The $L^1$ bound on the gaps, the bounded weights and continuity of $\psi$ on $[0,C_*/8]$ control its cost and penalty uniformly in $\kappa$. For the original profile we keep the limiting penalty $\psi$ fixed. Then $\int[\widehat Q_\ell^{\mathrm{src}}p^{\mathrm{src}}+\psi(p^{\mathrm{src}})]\dd\Lambda_\ell^{\mathrm{src}}\to\mathcal E(p^{\mathrm{src}})$ by $L^1$ convergence of the gaps, convergence in measure of the bounded weights and integrability of $\psi(p^{\mathrm{src}})$. Combining these estimates, we obtain for some $C$ independent of $\kappa$
\begin{equation}\label{eq:reserve_energy}
 \limsup_{\ell\downarrow0}\mathcal E_\ell(\widetilde{\mathcal K}_\ell+\mathcal B_\ell)
 \leq(1-\kappa)\mathcal E(p^{\mathrm{src}})+C\kappa.
\end{equation}

Set $k=p^{\mathrm{src}}\rho_0$. Since $\int v_\ell^0\rho_{0,\ell}\dd\mu\dd\xi$ and $\|k\|_1$ equal one, comparison with $v$ gives
\[
 \begin{aligned}
 \|u\rho_{0,\ell}-k\|_1
 &\leq \|u-v\|_{L^1(\Lambda_\ell^{\mathrm{src}})}+(1-\kappa)\|p^{\mathrm{src}}(\rho_{0,\ell}-\rho_0)\|_1\\
 &\quad+\kappa\|v_\ell^0\rho_{0,\ell}-k\|_1
 \leq o(1)+2\kappa.
 \end{aligned}
\]
Finally, let $\kappa_j\downarrow0$. For each $\kappa_j$ choose $\ell_j\downarrow0$ such that for all admissible $\ell\leq\ell_j$ the density error is at most $3\kappa_j$, the estimate \eqref{eq:cap_margin} holds and the energy is at most $(1-\kappa_j)\mathcal E(p^{\mathrm{src}})+(C+1)\kappa_j$ by \eqref{eq:reserve_energy}. Use $\kappa_j$ on $\ell_{j+1}<\ell\leq\ell_j$. Pushing the second coordinate forward by $T$ proves \eqref{eq:recovery_density} and \eqref{eq:recenergy}, together with the density bound.
\end{proof}

\section*{Disclosure on AI Use}
ChatGPT (OpenAI) was used to assist with mathematical derivations,  language editing, literature search, consistency checks, and manuscript drafting. The authors assume responsibility for all content.

\end{document}